\documentclass[12pt, a4paper]{amsart}

\usepackage[
  hmarginratio={1:1},     
  vmarginratio={1:1},     
  textwidth=160mm,        
  textheight=220mm,       
  nomarginpar
]{geometry}

\usepackage[utf8]{inputenc}
\usepackage{hyperref}

\hypersetup{
	pdfstartview={FitH},
	colorlinks,
	linkcolor={blue},
	citecolor={blue},
	urlcolor={blue}
}

\usepackage{amsmath, amssymb, amsthm, mathtools,amsfonts,amssymb}
\usepackage[numbers]{natbib}
\usepackage{commath}

\usepackage{enumerate}
\usepackage{xcolor}
\numberwithin{equation}{section}

\newtheorem{theorem}{Theorem}[section]

\newtheorem{lemma}[theorem]{Lemma}

\newtheorem{proposition}[theorem]{Proposition}

\newcommand{\mfr}{metaplectic Wigner distribution}
\newcommand{\R}{\mathbb{R}} 
\newcommand{\rd}{\mathbb{R}^d} 
\newcommand{\rdd}{{\mathbb{R}^{2d}}}
\newcommand{\C}{\mathbb{C}} 
\newcommand{\ltrd}{L^2(\mathbb{R}^d)}

\newcommand{\Rea}{\operatorname{Re}}
\newcommand{\Ima}{\operatorname{Im}}

\mathtoolsset{showonlyrefs}

\newcommand{\W}{\mathcal{W}}
\newcommand{\diag}{\mathrm{diag}}
\newcommand{\J}{{\mathcal{J}}}
\newcommand{\V}{{\mathcal{V}}}
\newcommand{\D}{\mathcal{D}}
\newcommand{\Ro}{\mathcal{R}}
\newcommand{\A}{\mathcal{A}}
\newcommand{\B}{\mathcal{B}}
\newcommand{\G}{\mathcal{G}}
\newcommand{\bV}{\boldsymbol{\mathcal{V}}}
\newcommand{\bD}{\boldsymbol{\mathcal{D}}}
\newcommand{\bRo}{\boldsymbol{\mathcal{R}}}
\newcommand{\bA}{{\boldsymbol{\mathcal{A}}}}
\newcommand{\wbV}{\boldsymbol{\widehat{\mathcal{V}}}}
\newcommand{\wbD}{\boldsymbol{\widehat{\mathcal{D}}}}
\newcommand{\Sp}{{\mathrm{Sp}(4d,\R)}}

\newcommand{\Spp}{{\mathrm{Sp}(2d,\R)}}
\newcommand{\Mpp}{{\mathrm{Mp}(2d,\R)}}
\def\cK{\mathcal{ K}}
\def\inv{^{-1}}
\def\cS{\mathcal{ S}}
\def\intrdd{\int_{\rdd}}

\newcommand{\modsp}{modulation space}
\newcommand{\up}{uncertainty principle}

\newcommand{\tfr}{time-frequency representation}
\newcommand{\ft}{Fourier transform}
\newcommand{\stft}{short-time Fourier transform}
\newcommand{\fif}{if and only if}

\title[Extremal time-frequency representations for Lieb's  uncertainty principle]{Extremal time-frequency representations for Lieb's  uncertainty principle}

\author{Karlheinz Gr\"ochenig} 
\address[Karlheinz Gr\"ochenig]{University of Vienna, Oskar-Morgenstern Platz 1, 1090 Vienna, Austria}
\email{karlheinz.groechenig@univie.ac.at}

\author{Fabio Nicola}
\address[Fabio Nicola]{Dipartimento di Scienze Matematiche, Politecnico di Torino, Corso Duca degli Abruzzi 24, 10129 Torino, Italy}
\email{fabio.nicola@polito.it}

\author{Irina Shafkulovska}
\address[Irina Shafkulovska]{University of Vienna, Oskar-Morgenstern Platz 1, 1090 Vienna, Austria}
\email{irina.shafkulovska@univie.ac.at}

\begin{document}	
	\begin{abstract} 
We study Lieb's uncertainty principle for the class of \mfr s and
the extremizers of these inequalities. The best  constants depend on a
parametrizing symplectic matrix and lead to the question which is the
best \mfr\ for Lieb's uncertainty principle. Its answer  amounts to
solving an  optimization problem  on the Stiefel manifold. 
          	\end{abstract}
        \date{}
        \thanks{I.~Shafkulovska was funded in part by the Austrian Science Fund (FWF) [\href{https://doi.org/10.55776/Y1199}{10.55776/Y1199}] and
[\href{https://doi.org/10.55776/PAT5102224}{10.55776/PAT5102224}]. 
 For open access purposes, the authors have applied a CC BY public copyright license to any
author-accepted manuscript version arising from this submission.}
\allowdisplaybreaks
\belowdisplayshortskip0pt
        \maketitle

\section{Introduction}
Uncertainty principles are the cornerstone of quantum mechanics and,
in various ways, express that a signal with finite energy, commonly
understood as $f\in \ltrd$, cannot be concentrated arbitrarily well in
phase space. Historically, this phenomenon was first expressed in
terms of the Fourier pair $(f,\widehat{f})$ on $\rd\times \rd$, see
\cite{folland97,HJ95} and the references therein, and later took on  a genuine  phase-space version with joint phase-space representations on $\rdd$ such as the \emph{Wigner distribution}
\begin{equation}
    \W(f,g) (x,\omega) = \int_{\rd}f(x+\tfrac{t}{2})\overline{g(x-\tfrac{t}{2})}  e^{-2\pi i \omega \cdot t} \, dt,\quad f,g\in\ltrd,
\end{equation}
and the \emph{\stft}
\begin{equation}
     \hspace{22pt} V_{g}f(x, \omega) = \int_{\R^d}
            f(t) \overline{g(t-x)} e^{-2\pi i 
              \omega \cdot t}\, dt, \qquad \quad \ f,g\in\ltrd.
\end{equation}
The latter transform is more often encountered in signal processing than in quantum mechanics, but they are essentially equivalent due to the relation \cite[Lem.~4.3.1]{Groechenig2001}
\begin{equation}\label{eq:Wig_vs_STFT}
    \W(f,g)(x,\omega ) = 2^d e^{4\pi i \omega\cdot x}V_{g(-\cdot)} f(2x,2\omega).
\end{equation}
These joint phase space representations capture simultaneously the time and frequency information of $f\in\ltrd$:
using the translations $T_xf(t) = f(t-x)$ and modulations $M_\omega
f(t) = e^{2\pi i \omega \cdot t} f(t)$, the \stft\ can be written as
the inner product
\begin{equation}
    V_gf(x, \omega ) = \langle f, M_\omega T_x g \rangle \, ,
\end{equation}
and for \emph{windows} $g$ centered at zero, e.g., $g(t) = e^{-\pi t\cdot t}$, $V_g f(x,\omega)$ can be interpreted as the local frequency content of $f$ around time $x$. 

Both the Wigner distribution and the \stft\ satisfy many  \up s
analogous to the classical ones for Fourier pairs,
see~\cite{BonamiDemange2006,Demange2005,groch01,GroechenigZimmermann2001,NicolaTilli2022,NT20}
and their lists of references. In this work, we move our focus to generalizations of these transforms and their \up s.
\subsection{Metaplectic operators}
Metaplectic operators are a realization of the double cover $\Mpp$ of the symplectic group
\begin{equation}
    \Spp = \left\lbrace 
\A\in \R^{2d\times 2d}: \A\J\A^t =\J
    \right\rbrace,\quad \J = \begin{psmallmatrix}
        0  &I \\ -I & 0
    \end{psmallmatrix},
\end{equation}
as a group of unitary operators on $L^2(\R^d)$.
From the point of view of time-frequency analysis, they are the intertwining operators which intertwine the  symmetric time-frequency shift 
$\rho(x,\omega) = M_{\omega/2}T_x M_{\omega/2}
$
with the rescaling $\rho(\A\,\boldsymbol{\cdot}\,)$ as
\begin{equation}
    \widehat{\A} \rho(\lambda) \widehat{\A}^{-1} = \rho(\A\lambda),\quad \lambda\in\rdd, \ \A\in\Spp.
\end{equation}
The existence of such operators stems from representation theory arguments, but some of them are well-known and well-understood operators, such as 
the Fourier transform and unitary dilations.
\subsection{Generalized time-frequency representations}
The \stft\ satisfies the covariance principle \cite[Lem.~3.1.3]{Groechenig2001}
\begin{equation}
    \begin{split}
        V_{M_\xi T_z  g} (M_\eta T_y f)(x,\omega) 
     & =   e^{2\pi i (x\xi-y(\omega-\eta+\xi))}V_g f (x-y+z,\omega-\eta+\xi). 
    \end{split}
\end{equation}
We recently characterized all sesquilinear time-frequency representations which satisfy some form of a time-frequency covariance principle \cite{GroechenigShafkulovska2025}. 
It turns out, they are necessarily multiples of  \emph{metaplectic Wigner distributions}, namely, representations of the form
\[
\W_{\boldsymbol{\mathcal A}}(f,g)
\coloneqq \boldsymbol{\widehat{\mathcal A}}(f\otimes \overline{g}),
\qquad
f,g\in L^2(\rd)
\]
for some $\bA\in\Sp$. (Note that we will write $4d\times 4d$-matrices
in bold-face.)  
The name alludes to the fact that these representations have emerged
as generalizations of the \emph{classical Wigner distribution}. They
were already introduced in \cite{CorderoRodino2022}
and have subsequently been used in phase space analysis \cite{CorderoGiacchiRodino2024},
pseudodifferential calculus \cite{CorderoRodino2023}, and the  generation
of frames for $\ltrd$ \cite{CorderoGiacchi2024} and uncertainty
principles~\cite{CGM25,GroechenigShafkulovska_UP,GroechenigShafkulovska_MoreUP}. 

In \cite{GroechenigShafkulovska_UP,GroechenigShafkulovska_MoreUP} we developed a method to derive  \up s for the metaplectic \tfr s.  The
interest in this question is how the validity of an \up\ depends on
the particular symplectic matrix $\bA $  of the \tfr . So far the
underlying  question  has been

\begin{center}
    \emph{``For which \mfr s  is a version of a given \up\ 
  valid?''}
\end{center}

 The answers to this question depend on the nature of the \up ,
but according to \cite{GroechenigShafkulovska_UP,GroechenigShafkulovska_MoreUP} one can follow a clear  plan to answer
this question. 

The study of a whole  family of \tfr s, such as the \mfr s,  leads naturally to optimization
problems and motivates a new type  of questions:

\begin{center}
    \emph{Which symplectic matrix $\bA $ yields the optimal version of a
  given \up ?}
\end{center}

This  optimization problem is of interest in itself and will require
new ideas. As a by-product we will  obtain  some new insights
about the nature of \mfr s, in particular, we will see that the
validity of an \up\ for $W_\bA$ depends on a possibly new  invariant
of symplectic matrices which we call the uncertainty rank of $\bA $. 

In this paper we will focus on    Lieb's \up\  for \mfr s and
find the optimal \tfr s within this class.  The formulation of a
Lieb-type \up\ for \mfr s can be answered with the methods developed
in \cite{GroechenigShafkulovska_UP,GroechenigShafkulovska_MoreUP}, and has become straightforward.  By contrast,  the
optimization problem   poses new and
interesting  mathematical problems and requires new  techniques and 
arguments. 

As a compressed version of our first result we offer the following
statement.

\begin{theorem}\label{thm1}
Let $\bA = \big( \bA _{ij}\big)_{i,j = 1, \dots 4} \in \Sp$ be a
symplectic matrix with $d\times d$ blocks $\bA _{ij}$ and let $2 < p<\infty$. Suppose that
the submatrix $\begin{psmallmatrix}
        \bA_{12} & \bA_{14} \\
        \bA_{22} & \bA_{24}
    \end{psmallmatrix}$ is invertible. Then
for all $f,g\in L^2(\mathbb R^d)$
\begin{equation}\label{eq lieb inequality-0}
\|\W_{\boldsymbol{\mathcal A}}(f,g)\|_{L^p}
\le
\left(\tfrac{2}{p}\right)^{d/p}
\big|\det \begin{psmallmatrix}
        \bA_{12} & \bA_{14} \\
        \bA_{22} & \bA_{24}
    \end{psmallmatrix} \big| ^{\,1/p-1/2}
\|f\|_{L^2}\|g\|_{L^2}.
\end{equation}
\end{theorem}
Moreover, the constant $\left(\tfrac{2}{p}\right)^{d/p}
|\det \begin{psmallmatrix}
        \bA_{12} & \bA_{14} \\
        \bA_{22} & \bA_{24}
    \end{psmallmatrix} | ^{\,1/p-1/2}$ is sharp, and we will
    characterize all functions for which equality holds as suitably
    matched general Gaussians.

 Our main investigation will  focus on  determining {\em for which \mfr s
 $\W_\bA $ this constant  achieves its  minimum}, and in this sense we will
characterize the ``best'' \mfr s. Technically, the problem amounts to 
 an extremal problem in a subset of $2d\times d$-matrices,  the
 so-called  Stiefel manifold. For the precise formulations  see
 Theorem~\ref{thm:ext1} and Proposition~\ref{prop:local_maxima_stiefel}.

We also study the implications of Theorem~\ref{thm1} for a Wehrl-type entropy. By
differentiating \eqref{eq lieb inequality-0} with respect to $p$, one
obtains the following sharp entropy inequality for $W_\bA
(f,g)$. 
\begin{equation}
  \label{eq:in11}
-\int _{\rdd } |\W_\bA(f,g)(x,\omega)|^2 \, \log
|\W_\bA(f,g)(x,\omega)|^2 \,  dxd\omega \geq
 d + \log |\det \begin{psmallmatrix}
        \bA_{12} & \bA_{14} \\
        \bA_{22} & \bA_{24}
    \end{psmallmatrix} |\,  . 
\end{equation}
In this case, the characterization of the extremizers is more subtle,
Lieb \cite{Lieb1990} proved this entropy inequality for the \stft . He
stated that ``it is possible to show that equality is achieved only
when  $f$ and $g$ are matched Gaussians.  The proof
is complicated and will not be given; the reader is invited to find a
simple proof''. To the best of our knowledge, such a proof is not
available.   Only for the   Gaussian window $g (t)= e^{-\pi t\cdot t}$
 Carlen \cite{Carlen91} proved the uniqueness of the
optimizers. 

We will give a new proof of the entropy inequality~\eqref{eq:in11}  for
$V_gf$ that  facilitates the analysis of the extremizers. While our interest is
mainly in the \mfr s, the treatment of the extremizers may be  of
independent interest, as it  has attracted  considerable attention in other
contexts, see~\cite{frank23} for a survey of entropy minimizers.

\vspace{3mm}

 \textbf{Organization:} In Section~\hyperref[sec:prep]{2} we will revisit the \mfr s and
 introduce an invariant that describes for which symplectic matrices
 a qualitative  \up\  for $\W_\bA $  can be formulated meaningfully. In
 Section~\hyperref[sec:Lieb]{3} we formulate and prove Lieb's \up\ for \mfr s in several
 versions, including an entropy estimate. In Section~\hyperref[sec:optimization]{4}, our main
 contribution, we optimize the constant in Lieb's \up\ with respect to
 the parametrizing matrix $\bA $. In Section~\hyperref[sec:gen_optimization]{5} we verify that the \stft\
 and the Wigner distribution are in the class of optimal \mfr
 s. In Section~\hyperref[sec:linalg]{6} we  prove the necessary lemmata from the linear
 algebra of symplectic matrices. The final Section~\hyperref[sec:app]{7} returns to Lieb's
 inequalities for the 
 \stft. It  contains (i) a new proof
 characterizing the optimizers in Lieb's original \up\  that also works
 in higher dimensions, and (ii) a new proof for the entropy inequality
 that leads to the characterization of its extremizers.

 \vspace{3mm}

\textbf{Acknowledgement:} 
No AI was used in the research and in
writing this paper. 

\section{ Metaplectic Wigner distributions revisited}\label{sec:prep}
            The easiest way to study \up s for \mfr s is via a suitable matrix decomposition.
Symplectic matrices $\A\in\Spp$ admit a pre-Iwasawa decomposition of the form 
\begin{equation}\label{eq:iwasawa}
    \A = \begin{psmallmatrix}
        I & 0 \\ Q & I
    \end{psmallmatrix}\cdot 
    \begin{psmallmatrix}
        L & 0 \\ 0 & L^{-t}
    \end{psmallmatrix}\cdot
    \begin{psmallmatrix}
        A & B \\ -B & A
    \end{psmallmatrix}\eqqcolon \V_Q \D_L \Ro_{A+iB},  
  \end{equation}
  with $Q=Q^t \in \R^{d\times d}$, $L\in\mathrm{GL}(d,\R)$ and $U=A+iB
  \in\mathrm{U}(d,\C)$.

   The associated metaplectic operator $\widehat{\A}$ is   (up to a
   multiplicative constant $c\in\mathbb{T}$) given by their composition
   $\widehat{\A} =
   c\,\widehat{\V}_Q\widehat{\D}_L \widehat{\Ro}_U$. Here the operators 
   $$
   \widehat{\V}_Q f(t) = e^{\pi i t\cdot Qt}f(t) \qquad \text{  and }
   \qquad \widehat{\D}_L f(t) = |\det L|^{-1/2} f(L^{-1}t)
   $$
   are easy to
   understand, in particular, when it comes to uncertainty principles for $\W_\bA$, $\bA\in\Sp$ (note the change in dimension).   As long as the uncertainty is measured by a decay condition or an
$L^p$-norm, one can ignore the chirp $\wbV_Q$. The operator
 $\wbD_L$ is just a linear change of coordinates and  it affects only  the constants in the
 formulation of an \up. Thus the main contribution to the
 validity or failure of an \up\ for a \mfr\ $\W_\bA$ is the operator $
 {\boldsymbol{\widehat{\mathcal{R}}}}_U$ associated to the matrix  $U= A+iB \in U(2d, \C )$. 

 The symplectic matrices of the form $\Ro_{A+iB}=\begin{psmallmatrix}
        A & B \\ -B & A
    \end{psmallmatrix}$ belong to the subgroup $\cK := \Sp \cap O(4d,\R
    )$. This subgroup is compact and is a maximal compact subgroup of
    $\Sp$. It can be identified with the unitary group $U(2d,\C )$ via
    the identification $ \begin{psmallmatrix}
        A & B \\ -B & A
    \end{psmallmatrix} \mapsto U=A+iB $. The corresponding metaplectic
    operators mix time and frequency variables and can be understood
    as a  version of the \ft.
    Indeed, in
    some communities $\widehat{\Ro }_U$ with a diagonal $U$ is called a  fractional \ft.
    We will  mainly focus on the \mfr s $\W_{\bA }$ with
    $\bA = \bRo _U, U=A+iB \in U(2d,\C )$, and only occasionally
    remark on the modifications for general $\bA \in \Sp $.

\textbf{Notation.}    Throughout, we write a  $2d\times 2d$-matrix
$M\in\R^{2d\times 2d}$  in blocks of 
size $d\times d$ as  
$$
M = \Big( M_{jk}\Big)_{j,k = 1,2} =  \begin{psmallmatrix}
    M_{11} & M_{12} \\ M_{21} & M_{22}  \end{psmallmatrix}
$$
and a $4d\times 4d$-matrix  $\boldsymbol{S}$ analogously as $ \boldsymbol{S} = \Big( \boldsymbol{S}_{jk}\Big) _{j,k= 1, \dots, 4}$ with $d\times d$-blocks $S_{jk}$. 
We emphasize that
$2d\times 2d$-matrices are denoted with roman letters, whereas  $4d\times 4d$-matrices $\bA  $ are denoted with bold-face letters, as in $\W_{\bA } (f,g)$.
Throughout, we use the already established notation in \cite{CorderoGiacchi2024,GroechenigShafkulovska_UP}.
\subsection{An invariant for symplectic matrices}
 In ~\cite{GroechenigShafkulovska_UP,GroechenigShafkulovska_MoreUP} we distinguished three classes of \mfr  s
 $\W_\bA$, $\bA=\bV_Q\bD_L\bRo_U$. Underlying these cases is a new invariant of metaplectic
 matrices,
 constructed in the following way:
 \begin{enumerate}
 \item Choose a complex number $\tau \in \C , |\tau | =1$, such that
   the matrix 
   $\Ima(\tau U)$ is invertible. 
 \item  Consider the  symmetric $2d\times 2d$ matrix $P_\tau = \Ima(\tau U)^{-1}
   \Rea(\tau U)$ and its decomposition into $d\times d$ blocks $P_\tau =
\big( (P_\tau )_{ij}\big)_{i,j = 1,2}$.
 \item Compute the rank of the upper right block:
   \begin{equation}
     \label{eq:c1}
     k = k(\bA ) = \mathrm{rk} \big(P_\tau \big)_{12} \, .
   \end{equation}
Then $P_\tau
$ is defined for all but finitely many values of $\tau $
\cite[Lem.~4.3]{GroechenigShafkulovska_UP}. We will see that $k(\bA )$  is independent of the value
of $\tau $, as long as $P_\tau$ is defined,  see Proposition \ref{lem:tau_indep}. 
 \end{enumerate}
The value of $k$ determines whether and in what form an
 \up\ for the \mfr\ $\W_{\bA } (f,g)$ holds. 
 We may therefore  call the invariant $k$ the \emph{uncertainty rank} of $\bA
 $. The following cases summarize the insight from our
 previous work by means of $k (\bA ) $: 

\noindent\textbf{Case 1: $k=0$ (trivial case).} If $k=0$, then
$P_\tau = \begin{psmallmatrix}
    (P_\tau) _{11} & 0 \\ 0 & (P_\tau) _{22}
\end{psmallmatrix}$ is 
 block-diagonal with   $d\times d$-blocks.  It follows that $U^tU$ is also
  block-diagonal~\cite{GroechenigShafkulovska_MoreUP}. In this case,  there exist matrices $\Omega\in \mathrm{GL}(2d,\R)$ and $\A,\B\in\Spp$ such that
\begin{equation}\label{eq:case1}
    |\W_\bA (f,g)| = |\widehat{D}_\Omega (\widehat\A f\otimes \widehat{\B} g)|,\quad f,g\in\ltrd.
\end{equation}
Since the operators $\widehat{\A}$, $\widehat\B$ are unitary, one can
choose non-zero  $f$ and $g\in \ltrd $ so that $\W_{\bA } (f,g)$ has
compact support, which will violate any \up\ that is formulated by a
decay or integrability condition. 

\noindent\textbf{Case 2: $0<k<d$ (partial case).} In this case
neither $P_\tau $ nor  $U^tU$ are  block-diagonal. Again   there
exist matrices $\Omega\in \mathrm{GL}(2d,\R)$ and $\A,\B\in\Spp$,  such that
\begin{equation}\label{eq:case2}
    |\W_\bA (f,g)| = |\widehat{D}_\Omega (V^k_{\widehat{\B} g} \widehat{\A} f)|,\quad f,g\in\ltrd.
\end{equation}
Here, 
$V^k_g f$ is a  partial  \stft\ that has only $k$ active
coordinates. Its action is best described  on elementary tensors in
$f_1 \otimes f_2$ and $g_1 \otimes g_2 \in L^2(\R^k)\otimes
L^2(\R^{d-k})$ by 
\begin{equation}\label{eq:case2.1}
        V^k _g f(x_1,x_2,\omega_1,\omega_2) 
         = V_{g_1}f_1 (x_1,\omega_1)
        \cdot f_2(x_2) \overline{g_2(-\omega_2)}, 
\end{equation}
\newline In this case $0<k<d$, qualitative \up s for $\W_\bA (f, g)$
can still be
derived~\cite{GroechenigShafkulovska_UP,GroechenigShafkulovska_MoreUP},
but  since $f_2,g_2$ may be arbitrary,  they cannot be subject to quantitative \up s.

\noindent\textbf{Case 3: $k=d$ (full STFT).} In this case
neither $P_\tau $ nor $U^tU$ are  block-diagonal, and the upper
right $d\times d$-block of  $P_\tau$  has rank $d$, i.e., $(P_\tau )_{12}$ 
is an invertible matrix. The \mfr\ takes the
following form: there exist matrices $\widetilde{Q}_\bA =\widetilde{Q}_\bA^t \in\R^{2d\times 2d}$, $\Omega\in \mathrm{GL}(2d,\R)$
and $\A,\B\in\Spp$,  such that  
\begin{equation}\label{eq:case3}
    \W_\bA (f,g) = \wbV_{\widetilde Q_\bA}\wbD_\Omega (V_{\widehat{\B} g}
    \widehat\A f),\quad f,g\in\ltrd. 
\end{equation}
The operator  $\wbD_\Omega$ is merely a linear change of coordinates,
whose effect can easily be traced in transferring an \up\ from the
\stft\ to $\W_\bA$.

 The matrices $\Omega, \A,\B$ in ~\cite{GroechenigShafkulovska_MoreUP}  depend not only on $\bA$, but also on $\tau$ and can be explicitly computed. 
 For later use, we recall that we can express $\Omega_\tau$ as
\begin{equation}\label{eq:OmegaAB_explicit}
    \begin{split}
        \Omega_\tau(\bA) & = LB_\tau \,\begin{psmallmatrix}
            (P_\tau)_{12} & 0 \\ 0 & I_d
        \end{psmallmatrix}
        \begin{psmallmatrix}
            0 & I_d \\ I_d & 0
        \end{psmallmatrix}.
    \end{split}
    \end{equation}

The symplectic matrices with invariant $k(\bA ) = d$ arise in  the
context of \modsp\ norms in the work of Cordero and
Giacchi~\cite[Cor.~4.4]{CorderoGiacchi2024} under the name of
shift-invertible matrices. They derived  the following, different description of
\mfr s: 

Given $\bA $, we introduce the $2d\times 2d$  submatrices
$$
\quad E_{\bA} = \begin{psmallmatrix}
        \bA_{11} & \bA_{13} \\
        \bA_{21} & \bA_{23}
    \end{psmallmatrix}, 
    \quad 
    \mathcal{E}_{\bA} = \begin{psmallmatrix}
        \bA_{12} & \bA_{14} \\
        \bA_{22} & \bA_{24}
      \end{psmallmatrix} 
      \quad \text{ and } \quad  
      \delta_\bA = E_\bA^{-1} \mathcal{E}_\bA \, \diag(-I_d, I_d)\, .
$$    
Then by~\cite[Cor.~4.4,~Thm.~4.7]{CorderoGiacchi2024}, one can  decompose
$\W_\bA$ alternatively  as
\begin{equation}\label{eq:CorderoGiacchi_decomp}
    \W_\bA(f,g) = \wbD_{E_\bA} \wbV_{N_\bA} V_{\widehat{\delta}_\bA g} f,
\end{equation}
and $N_\bA$ is suitable matrix which can be computed
explicitly in terms of $\bA$.
Somewhat surprisingly,
$\delta_\bA =   E_\bA^{-1} \mathcal{E}_\bA\diag(-I_d,I_d)$ is
symplectic, which is not obvious, and is a corollary of the proof.

 The benefit of this decomposition is the clear independence of $\tau$, but the disadvantage is the lack of a geometrical explanation of the decomposition. 
 While the decomposition of Cordero and Giacchi  in  \eqref{eq:CorderoGiacchi_decomp} is useful for the case of full rank, the compositions \eqref{eq:case1}  - \eqref{eq:case3} are needed when arbitrary \mfr s are considered and no restrictions imposed. We will alternate between the two decompositions and reformulate \eqref{eq:CorderoGiacchi_decomp} as follows. 
\begin{lemma}\label{lem:mixed_decomp} 
    Let $\bA=\bV_Q\bD_L\bRo_U\in\Sp$ with $k(\bA)=d$. Then both $E_\bA $ and $ \mathcal{E} _\bA $ are invertible,
    and  
    \begin{equation}
        \W_\bA(f,g) = \wbV_{Q_\bA} \wbD_{\mathcal{E}_\bA \diag(-I_d,I_d)} V_g (\widehat{\mathcal{S}}_\bA f) 
    \end{equation}
    for some symmetric $Q_\bA = Q_\bA^t\in\R^{2d\times 2d}$ 
    and 
    \begin{equation}\label{eq:def:S_bA}
        \quad \mathcal{S}_\bA = \diag(-I_d, I_d)\mathcal{E}_\bA^{-1}E_\bA = \diag(-I_d, I_d)\mathcal{E}_{\bRo_U}^{-1}E_{\bRo_U} .
    \end{equation}
\end{lemma}
\begin{proof}
We begin by recalling the symplectic covariance of the \stft\
    ~\cite[Lemma~9.4.3]{Groechenig2001}. Set $(x',\omega ') = \delta_\bA \inv
    (x,\omega )$, then for $ f,g\in\ltrd$ we have 
    $$
    V_{\widehat{\delta_\bA}  g} \widehat{\delta_\bA} f(x,\omega ) = e^{\pi i x'\cdot \omega ' -
      x\cdot \omega }  V_gf (\delta_\bA \inv (x,\omega )) = \bV_{Q'}\wbD_{\delta_\bA} V_g f (x,\omega ) \, 
    $$ 
    with
    \begin{equation}
         Q' = \tfrac{1}{2}\left(\delta_\bA^{-t} \begin{psmallmatrix}
             0 & I_d \\ I_d & 0
         \end{psmallmatrix}\delta_\bA^{-1} -\begin{psmallmatrix}
             0 & I_d \\ I_d & 0
         \end{psmallmatrix} \right).
    \end{equation}
         Since 
         \begin{equation}
             \widehat{\D}_L \widehat{\V}_Q = \widehat{\V}_{L^{-t}QL^{-1}} \widehat{\D}_L, \qquad \D_L,\, \V_Q\in\Spp, 
         \end{equation}
         we can rewrite \eqref{eq:CorderoGiacchi_decomp} for  $\W_\bA(f,g)$ as
   \begin{equation}
        \W_\bA(f,g) =   
    \wbD_{E_\bA} 
    \wbV_{N_\bA} \wbV_{Q'}\wbD_{\delta_\bA} V_{g} (\widehat{\delta}_\bA^{-1} f)
    =    
    \wbV_{E_\bA^{-t} (N_\bA+Q') E_\bA^{-1}} \wbD_{E_\bA} \wbD_{\delta_\bA} V_{g} (\widehat{\delta}_\bA^{-1} f).
  \end{equation}
  Clearly, $\mathcal{S}_\bA = \delta_\bA^{-1}$, and we complete the proof with
  \begin{equation}
          Q_\bA  = Q'+E_\bA^{-t} N_\bA E_\bA^{-1}, \quad
          E_\bA \delta_\bA = \mathcal{E}_\bA \diag(-I_d, I_d).
  \end{equation}
  The latter factorization in \eqref{eq:def:S_bA} follows from Lemma \ref{lem:ABP-det}.
\end{proof}
Lemma \ref{lem:mixed_decomp} can alternatively be derived from \eqref{eq:case3} with several auxiliary statements about the linear algebra of symplectic matrices, which we postpone to  Section~\ref{sec:linalg}.
The matrix $Q_\bA$ can also be computed explicitly.  Since it does
not  contribute  to the  uncertainty principle, we omit its formula.

Since $\{ \bA : \det (P_\tau )_{12} \neq 0\}$ is a submanifold of
smaller dimension, Cases 1 and 2, i.e., $k(\bA ) < d$,  must be
considered exceptional, and Case 3 is the generic situation of a \mfr.

\section{Lieb's \up\ for \mfr s}\label{sec:Lieb}
We recall Lieb's uncertainty principle  for the \stft ~\cite{Lieb1990}:
for all $2\leq p<\infty$
\begin{equation}\label{eq:lieb_Vgf}
    \|V_g f\|_{L^p}
\leq
\left(\tfrac{2}{p}\right)^{d/p}
\|f\|_{L^2}\|g\|_{L^2} \qquad
f,g\in L^2(\mathbb R^d).
\end{equation}
If $1\leq p\leq 2$, then the reverse inequality holds: 
\begin{equation}\label{eq:reverse_lieb_Vgf}
    \|V_g f\|_{L^p} \geq 
\left(\tfrac{2}{p}\right)^{d/p}
\|f\|_{L^2}\|g\|_{L^2} \qquad
f,g\in L^2(\mathbb R^d).
\end{equation}
The constant $\left(\tfrac{2}{p}\right)^{d/p}$ in \eqref{eq:lieb_Vgf}
and \eqref{eq:reverse_lieb_Vgf} is sharp.   
Lieb characterized
\emph{all} extremizers of these inequalities~\cite{Lieb1990}. 
If $p\not=2$ and $f,g\in L^2(\mathbb{R}^d)\setminus\{0\}$, equality in
\eqref{eq:lieb_Vgf} and in \eqref{eq:reverse_lieb_Vgf}  is assumed if
and only if 
$f$ and $g$ are matched Gaussians, i.e., there exist real-valued,
symmetric 
$d\times d$ matrices $H,Q$ with $H$  positive definite,  complex vectors $b_1, b_2\in \C ^d$, $c_1, c_2
\in \C $, such that
$$
f(x) =  e^{-H x\cdot x + i Q x\cdot x + b_1\cdot x + c_1} , \quad g(x) 
=  e^{-H x\cdot x + i Q x\cdot x + b_2\cdot x + c_2} \, .
$$
In the language of metaplectic operators, 
this translates to
\begin{equation}\label{eq:def:matched_Gauss}
    f = c_f \rho (\lambda _1)\widehat{\V}_Q \widehat{\D}_L \varphi,\quad  
    g = c_g \rho (\lambda _2) \widehat{\V}_Q \widehat{\D}_L \varphi, \quad \varphi(t) = e^{-\pi t\cdot t},\ H = \pi  L^{-t}L^{-1}.
\end{equation}
Since the Gaussian $\varphi$ is an eigenfunction of all $\widehat \Ro_U$,
$U\in\mathrm{U}(d,\C)$ \cite[Prop.~252]{Gosson2011}, by the
pre-Iwasawa decomposition \eqref{eq:iwasawa} we can simply say that a
generalized Gaussian is a multiple of a time-frequency shifted
$\widehat{\G} \varphi$ for some $\G\in\Spp$, and  matched Gaussians
are multiples of two, not necessarily identical, time-frequency
shifts  of $\widehat{\G} \varphi$ for some $\G\in \Spp$. 

Lieb's proof was formulated only in dimension $d=1$, the extension of
his argument to higher dimensions is not straightforward and might
require some algebraic geometry. We will therefore give a different
and simpler  proof for the extremizers  that avoids the solution of a
functional equation and subtle arguments of measurability, see Section~\ref{sec:app}. 

Lieb's \up\ is a quantitative \up . It expresses an inequality with
a sharp constant and also includes  a statement about the extremizers.

\subsection{Lieb-type inequalities for $\W_{\bA }$}

 We are interested in the validity of Lieb's \up\ for  the
 \mfr\ $\W_\bA (f,g)$, where  $\bA\in\Sp$ is  a symplectic matrix.

As is  to be expected from our previous experience with \mfr
s~\cite{GroechenigShafkulovska_UP,GroechenigShafkulovska_MoreUP}, the answer depends on the  invariant  $k=k(\bA )$
introduced in \eqref{eq:c1}.   

\begin{proposition}\label{prop:non-Lieb-case}
Let $\bA\in \Sp$. 
Suppose that there exists a $p\neq 2$, $1\leq p<\infty$, and a constant $C>0$ such that
\begin{equation}
  \label{eq:cc1}
\|\W_{\boldsymbol{\mathcal A}}(f,g)\|_{L^p}
\le C\,\|f\|_{L^2}\|g\|_{L^2}  
\qquad
\text{ for all } \, f,g\in L^2(\mathbb R^d),\ \text{if }p>2\text{, or}
  \end{equation}
\begin{equation}\label{eq:cc1-1}
\|\W_{\boldsymbol{\mathcal A}}(f,g)\|_{L^p}
\geq C\,\|f\|_{L^2}\|g\|_{L^2}  
\qquad
\text{ for all } \, f,g\in L^2(\mathbb R^d),\ \text{if }p<2.\text{\textcolor{white}{, or}}
  \end{equation}
Then $$
k(\bA ) = d \, .
$$
\end{proposition}

\begin{proof}
  We show that for $k(\bA ) < d$ Lieb's inequality cannot hold. 

\noindent
Assume first  that $k(\bA ) = 0$. Then there exist $\Omega\in \mathrm{GL}(2d,\R)$ and $\A,\B\in\Spp$ such that
\begin{equation}
    |\W_\bA (f,g)| = |\widehat{D}_\Omega (\widehat{\A} f\otimes \widehat{\B} g)|,\quad f,g\in\ltrd.
  \end{equation}
  Then for any $1\leq p<\infty $ we have 
  $$
\|  \W_\bA (f,g) \|_{L^p} = |\det \Omega | ^{1/p-1/2} \|\widehat{\A} f
\|_{L^p} \|\widehat{\B} g \|_{L^p} \, .$$
If  a Lieb-type inequality \eqref{eq:cc1} were valid, then   one would
obtain   the bound
\[
\|\widehat{\A} f
\|_{L^p} \|\widehat{\B} g \|_{L^p} \leq C \| f
\|_{L^2} \| g \|_{L^2} = C \|\widehat{\A} f
\|_{L^2} \|\widehat{\B} g \|_{L^2}  \qquad
\forall f,g\in L^2(\mathbb R^d) \, .
\]
Thus $\| f
\|_{L^p} \| g \|_{L^p} \leq C \| f
\|_{L^2} \| g \|_{L^2} $ for all $f,g\in L^2(\R^d)$, which is obviously  false. The case \eqref{eq:cc1-1} follows analogously.

Next assume that $1 \leq k(\bA ) < d$.  According to \eqref{eq:case2},  $\W_{\boldsymbol{\mathcal A}}(f,g)$ can be written in terms of a partial short-time Fourier transform
$ V^k$, $1\le k< d$ with $k=k(\bA )$ as  
$$
    |\W_\bA (f,g)| = |\widehat{D}_\Omega (V^k_{\widehat{\B} g} \widehat{\A} f)|,\quad f,g\in\ltrd.$$
    We now choose $f$ and $g$ in the specific form
    $f= \widehat{\A} \inv (f_1 \otimes f_2)$ and     $g= \widehat{\B} \inv
    (g_1 \otimes g_2)$ for $ f_1\otimes f_2, g_1\otimes g_2 \in
\cS(\R^k)\otimes \cS(\R^{d-k})$, $f_1,g_1\not=0$. Then  by \eqref{eq:case2.1} 
$$
  \W_{\bA } (f, g)(x,\omega )  = \widehat{D}_\Omega (V^k_{\widehat{\B} g}
  \widehat{\A} f)(x,\omega )  = \widehat{D}_\Omega \left( V_{g_1} f_1 (x_1,
  \omega _1) f(x_2) \overline{g(-\omega _2)}\right)
  $$
  and
  \begin{align*}
 \|  \W_{\bA } (f, g)\|_{L^p} &= \|\widehat{D}_\Omega (V^k_{g_1 \otimes g_2}
 f_1 \otimes f_2)(x,\omega ) \|_{L^p} \\
& = | \det \Omega |^{1/p - 1/2}
    \|V_{g_1}f_1\|_{L^p} \|f_2\|_{L^p} \|g_2\|_{L^p}.
        \end{align*}
Thus, again \eqref{eq:cc1} would imply $\| f
\|_{L^p} \| g \|_{L^p} \leq C \| f
\|_{L^2} \| g \|_{L^2} $ for all $f,g\in \cS(\R^{d-k})$, which is false. The case \eqref{eq:cc1-1} follows analogously.  
\end{proof}
If the invariant of $\bA $ is $k(\bA ) = d$, then we obtain a
straightforward generalization of Lieb's inequality. 
\begin{theorem}\label{thm thm1}
Suppose that $k(\bA ) = d$ and $2 < p<\infty$. Then
for all $f,g\in L^2(\mathbb R^d)$
\begin{equation}\label{eq lieb inequality}
\|\W_{\boldsymbol{\mathcal A}}(f,g)\|_{L^p}
\le
\left(\tfrac{2}{p}\right)^{d/p}
|\det \begin{psmallmatrix}
        \bA_{12} & \bA_{14} \\
        \bA_{22} & \bA_{24}
    \end{psmallmatrix}| ^{\,1/p-1/2}
\|f\|_{L^2}\|g\|_{L^2}.
\end{equation}
Moreover, the constant $\left(\tfrac{2}{p}\right)^{d/p}
|\det \begin{psmallmatrix}
        \bA_{12} & \bA_{14} \\
        \bA_{22} & \bA_{24}
    \end{psmallmatrix} | ^{\,1/p-1/2}$ is sharp, and  equality holds  if and
only if $f$ or $g$ is the zero function, or  $f,g$ are the $\widehat{\mathcal{S}}_\bA$-matched Gaussians
\begin{equation}\label{eq:c9-alt}
    f = c_f \rho (\lambda _1)\widehat{\G}\varphi,\quad g= c_g \rho
    (\lambda _2) \widehat{\mathcal{S}}_\bA \widehat{\G}\varphi
\end{equation}
for some $\G\in\Spp$, $\lambda _1,\lambda _2 \in \rdd$, and $c_f,c_g\in\C$. 
\end{theorem}
\begin{proof}
We recall the notation
\begin{equation}
    E_{\bA} = \begin{psmallmatrix}
        \bA_{11} & \bA_{13} \\
        \bA_{21} & \bA_{23}
    \end{psmallmatrix}, \qquad \mathcal{E}_{\bA} = \begin{psmallmatrix}
        \bA_{12} & \bA_{14} \\
        \bA_{22} & \bA_{24}
    \end{psmallmatrix}
\end{equation}
introduced in \cite{CorderoGiacchi2024}.
By Lemma \ref{lem:mixed_decomp},
one has
$$
\bigl|\W_{\boldsymbol{\mathcal A}}(f,g)\bigr|
=
|\wbD_{\mathcal{E}_\bA\diag(-I_d,I_d)}
V_{g}\,
\widehat{\mathcal S}_\bA\,f|,\quad \mathcal{S}_\bA = \diag(-I_d,I_d) \mathcal{E}_\bA^{-1} {E}_\bA.
$$
The conclusion now  follows from Lieb's inequality
\eqref{eq:lieb_Vgf}:
\begin{equation}\label{eq:Lieb-applied-toW_bA}
\begin{split}
\|\W_{\boldsymbol{\mathcal A}}(f,g)\|_{L^p} &=    \|\bD_{\mathcal{E}_\bA\diag(-I_d,I_d)}
V_{g}\,
\widehat{\mathcal {S}}_\bA \,f\|_{L^p} \notag \\
&= |\det \mathcal{E}_\bA | ^{1/p-1/2} \|V_{  g} \widehat{\mathcal{S}}_\bA
  f\|_{L^p} \notag  \\
&\leq \left(\tfrac{2}{p}\right)^{d/p}  |\det \mathcal{E}_\bA | ^{1/p-1/2} \|{\widehat{\mathcal{S}}_\bA  f}\|_{L^2} \,
  \|{g}\|_{L^2} \notag \\
&= \left(\tfrac{2}{p}\right)^{d/p} |\det \mathcal{E}_\bA| ^{\,1/p-1/2}
\|f\|_{L^2}\|g\|_{L^2} \, .
  \end{split}
  \end{equation}
  If $f$ or $g$ are the zero function, then equality clearly holds.  
Since the constants in Lieb's inequality  \eqref{eq:lieb_Vgf} are
attained by  a pair of matched Gaussians, 
equality above for non-zero $f,\, g$ is attained if and only if  
\begin{equation}
    \begin{split}
\widehat{\mathcal{S}}_\bA f&= c_f\rho (\lambda _1) \widehat{\G} \varphi,\qquad  
        g=c_g \rho (\lambda _2)  \widehat{\G} \varphi
    \end{split}
\end{equation}
for some $\G\in\Spp$, $\lambda _1, \lambda _2\in\rdd$, and
$c_f,c_g\in\C$. By changing $\G \to \mathcal{S}_\bA \inv
\G $ and redefining $\lambda _j$ one obtains  \eqref{eq:c9-alt}. 
\end{proof}
In the alternative factorizations \eqref{eq:case3} and \eqref{eq:CorderoGiacchi_decomp}, the determinant in the optimal constant can be expressed alternatively as
\begin{equation}\label{eq:const_alt}
     |\det \mathcal{E}_\bA|  = |\det \Omega_\tau(\bA)|  =  |\det {E}_\bA| .
\end{equation}

\subsection{Reverse Lieb-type inequality}\label{subsec:reverse_Lieb}
One treats the case $1\leq p<2$ and the  reverse Lieb-type
inequality analogously. In this case the inequalities change from $\leq $ to $\geq
$.  

\begin{theorem} \label{lb-rev}
Suppose that $k(\bA ) = d$ and $1 \leq  p<2$.  Then
\begin{equation}\label{eq lieb inequality reverse}
\|\W_{\boldsymbol{\mathcal A}}(f,g)\|_{L^p}
\geq
\left(\tfrac{2}{p}\right)^{d/p}
|\det \begin{psmallmatrix}
        \bA_{12} & \bA_{14} \\
        \bA_{22} & \bA_{24}
    \end{psmallmatrix} |^{\,1/p-1/2}
\|f\|_{L^2}\|g\|_{L^2} \qquad
\text{ for all } f,g\in L^2(\mathbb R^d).
\end{equation}
Again, the constant $\left(\tfrac{2}{p}\right)^{d/p}  |\det \begin{psmallmatrix}
        \bA_{12} & \bA_{14} \\
        \bA_{22} & \bA_{24}
    \end{psmallmatrix} | ^{\,1/p-1/2}$ is sharp, 
and  is attained by matched  Gaussians as
in~\eqref{eq:c9-alt}.  
\end{theorem}
\begin{proof}
  The proof is the same as the proof of Theorem \ref{thm thm1} by
  changing the direction of the inequality in
  \eqref{eq:Lieb-applied-toW_bA}. 
\end{proof}

\subsection{Wehrl-type entropy}
 The (Wehrl) entropy of a quantum mechanical state $f$ with
 $\|f\|_{L^2} = 1$  is defined as
 $$
 S(f) = - \int _{\rdd } |V_\varphi f(x,\omega )|^2 \log |V_\varphi f(x,\omega )|^2 \,
 dx d\omega  \, 
 $$
 for the Gaussian window $\varphi (t) = 2^{d/4} e^{-\pi t^2}$.
 Lieb~\cite{Lieb78} proved Wehrl's conjecture that the entropy
 satisfies $S(f) \geq d$, and Carlen~\cite{Carlen91} showed that
 time-frequency  shifted Gaussians are the only minimizers.
 Subsequently Lieb~\cite{Lieb1990} proved the entropy inequality for
 arbitrary \stft  s, namely,
\begin{equation}\label{eq:def:stft_entropy}
    S_{stft}(f,g) = -\int_{\rdd }  |V_g f(x,\omega)|^2 \, \log  |V_g
    f(x,\omega)|^2 \, dxd\omega \geq d \, , 
\end{equation}
 and remarked without explicit proof that holds  if and only if
       $f$ and $g$ are matched Gaussians.

Analogously to \eqref{eq:def:stft_entropy}, one may now define an entropy for the \mfr s $\W_{\bA }$ by  
\begin{equation} 
    S_{\bA}(f,g) = -\int \Phi(|\W_\bA(f,g)(x,\omega)|^2) \, dxd\omega, \qquad
\text{with }\ \Phi(x)=x\log x.
\end{equation}
Then a similar entropy inequality holds with a constant depending on
$\bA $. To keep track of the dependence of the optimal constants on
$\bA $ and $p$, we
introduce  the quantities
\begin{equation} 
    K_{\bA, p}\coloneqq \left(\tfrac{2}{p}\right)^{d/p}  |\det \begin{psmallmatrix}
        \bA_{12} & \bA_{14} \\
        \bA_{22} & \bA_{24}
    \end{psmallmatrix}| ^{\,1/p-1/2} \, .
\end{equation}
Then $K_{\bA , p}$ is precisely the optimal constant in Lieb's
inequalities for the \mfr\ $\W_{\bA }(f,g)$, cf. \eqref{eq:const_alt}. 
This  constant will be important for the computation of the
entropy. 
\begin{theorem}
    Let $\bA\in \Sp$ with $k(\bA) = d$.  Then     for all $\|f\|_{L^2}=\|g\|_{L^2}=1$
    \begin{equation} \label{eq:en1}
         S_{\bA}(f,g) = -\int \Phi(|\W_\bA(f,g)(x,\omega)|^2) \,
         dxd\omega \geq  d + \log |\det \begin{psmallmatrix}
        \bA_{12} & \bA_{14} \\
        \bA_{22} & \bA_{24}
    \end{psmallmatrix} |\,  . 
       \end{equation}
       The constant is sharp, and  equality holds  if and only if
       $f$ and $g$ are $\mathcal{S}_\bA$-matched Gaussians
       \begin{equation}
    f = c_f \rho (z_1) \widehat{\G}\varphi,\quad g= c_g \rho (z_2) \widehat{\mathcal{S}}_\bA\widehat{\mathcal{G}}\varphi
\end{equation}for some $\mathcal{G}\in\Spp$ and $z_1,z_2 \in \rdd$. 
\end{theorem}
\begin{proof}
The entropy is the change of the $L^p$-norm, since $\frac{d}{dp}\int
|F|^p = \int |F|^p \log |F|$. Therefore, formally  \eqref{eq:en1}
follows by differentiating the Lieb-type inequality \eqref{eq lieb
  inequality}  with
respect to $p$. Since  equality holds for $p=2$, the right-sided
derivative of \eqref{eq lieb
  inequality} implies that 
\begin{equation}
  \label{eq:cc2}
  \int_{\mathbb R^{2d}}
\Phi\!\left(\bigl|\W_{\boldsymbol{\mathcal A}}(f,g)(x,\omega)\bigr|^2\right)
\,dx\,d\omega
\leq 2\tfrac{d}{dp} K_{\bA,p}^p\big|_{p=2},
\end{equation}
for $\|f\|_{L^2}=\|g\|_{L^2}=1$. 
    Indeed, for  $2<p<\infty$ 
    \begin{align}
        &  \phantom{=}\tfrac{d}{dp} \int_{\rdd}|\W_\bA(f,g)(x,\omega)|^p\, dx d\omega \\
        & =  \int_{\rdd} |\W_\bA(f,g)(x,\omega)|^p \log|\W_\bA(f,g)(x,\omega)|\, dx d\omega\\
        & =  \tfrac{1}{p} \int_{\rdd}
          \Phi(|\W_\bA(f,g)(x,\omega)|^{p})\, dx d\omega \, .
    \end{align}
The interchange of derivative and integral is justified as
in~\cite{Lieb1990}. Furthermore,   with  $\mathcal{E}_\bA=\begin{psmallmatrix}
        \bA_{12} & \bA_{14} \\
        \bA_{22} & \bA_{24}
    \end{psmallmatrix}$, we obtain 
    \begin{align*}
        \tfrac{d}{dp} K_{\bA,p}^p & = \tfrac{d}{dp}
        \left(\tfrac{2}{p}\right)^{d}
        |\det \mathcal{E}_\bA |^{1-p/2} \\
        & =-\tfrac{d}{p}\left(\tfrac{2}{p}\right)^d
         |\det \mathcal{E}_\bA |^{1-p/2} -
    \tfrac{\log |\det \mathcal{E}_\bA |}{2}\left(\tfrac{2}{p}\right)^d |\det \mathcal{E}_\bA |^{1-p/2}\\
        & = -K_{\bA,p}^p \left(\tfrac{d}{p}+\tfrac{\log |\det \mathcal{E}_\bA|}{2}\right).
    \end{align*}
    Since $\norm{\W_\bA(f,g)}_{L^2} = \norm{f}_{L^2}\norm{g}_{L^2}$, we can conclude that 
    \begin{align*}
        \int \Phi(|\W_\bA(f,g)(x,\omega)|^2) \, dxd\omega & = 2 \lim\limits_{p \searrow 2} \tfrac{1}{p} \int_{\rdd} \Phi(|\W_\bA(f,g)(x,\omega)|^{p})\, dx d\omega \\
        & \leq -2\lim\limits_{p\searrow 2}  K_{\bA,p}^p 
          \left(\tfrac{d}{p}+\tfrac{\log |\det \mathcal{E}_\bA |}{2}\right) \\
          & = -
          \left(d  + \log |\det \mathcal{E}_\bA| \right),
    \end{align*}
    which is \eqref{eq:en1}, after switching signs.

    This bound is sharp, since the class of
functions $f,g$ that attain equality in \eqref{eq lieb inequality} is independent of $p$.
If $f$ and $g$ form an $\widehat{\mathcal{S}}_\bA$-matched pair of Gaussians of norm $1$ as in
\eqref{eq:c9-alt}, then we differentiate an identity in \eqref{eq:cc2} and
consequently the lower bound in the entropy inequality is attained by
matched Gaussians.

Assuming that the unique  extremizers of \eqref{eq:def:stft_entropy}
are matched Gaussians, the 
uniqueness of the optimizers in~\eqref{eq:en1} follows 
in an analogous fashion to Theorem \ref{thm thm1}. For the detailed
treatment of these  extremizers we refer to
Theorem~\ref{thm:entropy_gauss} in Section~\ref{sec:wehrlproof}.
\end{proof}

\subsection{The limiting case $p=\infty $} \label{subsec:lieb_infty}
 When $p=\infty$, Lieb's inequality amounts to the Cauchy-Schwarz inequality
\begin{equation}
    \norm{V_g f}_{L^\infty} = \sup  _{x,\omega \in \rd } |\langle f, T_xM_\omega g\rangle | \leq \norm{f}_{L^2}\norm{g}_{L^2} ,
\end{equation}
with equality if and only if $g=0$ or $f = cT_x M_\omega g$  for some $c\in\C$
and $(x,\omega ) \in \rdd$. For fixed nonzero $f$ and $g$, there is at most one point
$(x,\omega)\in\rdd$ at which equality holds.

The extension to \mfr s is straightforward. 
\newline
If $k(\bA) = d$, then by Lemma \ref{lem:mixed_decomp}, cf. notation in Lemma \ref{lem:mixed_decomp},
\begin{equation} \label{cs1}
   \begin{split}
    \norm{\W_\bA(f,g)}_{L^\infty} &= \norm{\wbD_{\mathcal{E}_\bA \diag(-I_d,I_d)}
V_{g}\widehat{\mathcal{S}}_\bA f}_{L^\infty} = |\det \mathcal{E}_\bA|^{-1/2}
    \norm{ V_{g}\widehat{\mathcal{S}}_\bA f}_{L^\infty}  \\
    &\leq |\det
    \mathcal{E}_\bA|^{-1/2} \|f\|_2 \, \|g\|_2 \, .
    \end{split}
\end{equation}
Equality holds \fif\ $f=0$ or $\widehat{\mathcal{S}}_\bA f= c T_x M_\omega g$ for some $x,\omega\in\rd$, $c\in\C$.

If $0 \leq k(\bA ) < d$, the inequality \eqref{cs1} cannot hold. The
argument is similar to  Proposition \ref{prop:non-Lieb-case},  as it
would  imply
\begin{equation}\label{eq:no-lieb-infty}
    \norm{f}_{L^\infty}\norm{ g}_{L^\infty} \leq
    C\norm{f}_{L^2}\norm{g}_{L^2},\quad f, g\in L^2(\R^{d-k})
\end{equation}
for some $0\leq k<d$, which is false.

\medskip

 \section{Optimization over symplectic rotations}\label{sec:optimization}
We now optimize the constant in Lieb's inequality  with respect to
$\boldsymbol{\mathcal A}$, that is, we look for 
the metaplectic Wigner distributions for which Lieb's uncertainty
principle is most restrictive. 
While so far we have followed the plan
of \cite{GroechenigShafkulovska_UP,GroechenigShafkulovska_MoreUP}, the optimization problem requires some new ideas and
will lead us to a better understanding of the nature of \mfr s. 

As we saw in Theorems \ref{thm thm1} and \ref{lb-rev}, the optimal constant in the Lieb-type inequalities~\eqref{eq:cc1}
and \eqref{eq:cc1-1} is
given by
$$
K_{\bA , p}  = \left(\tfrac{2}{p}\right)^{d/p}
|\det \mathcal{E}_\bA| ^{\,1/p-1/2} , \quad \mathcal{E}_\bA = \begin{psmallmatrix}
        \bA_{12} & \bA_{14} \\
        \bA_{22} & \bA_{24}
    \end{psmallmatrix}.
$$
For the upper inequality and $p>2$ we would like to
minimize this constant, for the lower inequality and $p<2$ we would
like to maximize this constant. In both cases we therefore seek
$$
\sup _{\bA } |\det \mathcal{E}_\bA| \, .
$$
However, we must impose  a restriction on the class of symplectic
matrices: if  $\bA\in\Sp$, $Q'=(Q')^t\in\R^{2d\times 2d}$, and
$L'\in\mathrm{GL}(2d,\R)$ then according to the
factorization~\eqref{eq:iwasawa}  
the modified symplectic matrix $\boldsymbol{\mathcal{B}} =
\bV_{Q'}\bD_{L'}\bA,$
has the corresponding submatrix
$$
\mathcal{E}_{{\boldsymbol{\mathcal{B}}}} = L' \mathcal{E}_{\bA},\qquad 
$$
and consequently
\begin{equation} \label{eq:hmhm2}
  \sup _{\bA \in \Sp} |\det \mathcal{E}_\bA| =   \sup _{\bA \in \Sp }
  \sup _{L'\in GL(2d,\R )} | \det (L') \det \mathcal{E}_\bA| = \infty
  \, . 
\end{equation}
Thus 
\begin{equation}\label{eq:inf_ill_def}
    \begin{split}
    \inf\limits_{\bA\in\Sp} K_{\bA,p} & = 0 \hspace{10pt}\qquad  \text{if }\ 2<p<\infty,\\
    \sup\limits_{\bA\in\Sp} K_{\bA,p} &= \infty \qquad  \text{ if }\ 1\leq p<2.
    \end{split}
\end{equation}
In light of \eqref{eq:inf_ill_def}
and the  discussion in Section \ref{sec:prep}, we restrict to the case $Q=0$ and $L=I$, i.e, 
$\bA = \bRo_U =\begin{psmallmatrix}
    A& B \\ -B & A
\end{psmallmatrix}$ 
for some unitary matrix  $U=A+iB \in \mathrm{U}(2d,\C)$.
This is precisely the subgroup of orthogonal matrices in the
symplectic group and coincides with a maximal compact subgroup of
$\Sp $. We abbreviate this maximal compact subgroup by
$$
\cK = \Sp\cap \mathrm{O}(4d,\mathbb R)
$$
and study the quantity 
$$
\inf_{\bA \in \cK } K_{\bA,p} =  \left(\tfrac{2}{p}\right)^{d/p}  \Big(\sup_{\bA
  \in \cK } 
|\det \mathcal{E}_\bA  | \Big)  ^{\,1/p-1/2} \qquad    \text{ for } p>2 \, .
$$
The optimization of the constant in the reverse Lieb-type inequality
with $1\leq p<2$ 
leads to 
\begin{align*}
   \sup_{\bA \in \cK }
   K_{\bA, p} =    \left(\tfrac{2}{p}\right)^{d/p} \Big(\sup   _{\bA
  \in \cK } 
|\det \mathcal{E}_\bA  | \Big) ^{\,1/p-1/2}
\end{align*}
Thus the task in both cases  is to solve the optimization problem 
$$
\sup _{\bA \in \mathcal{K}}
\; |\det \mathcal{E}_\bA |  \, .
$$
Our main result is as follows.

\begin{theorem} \label{thm:ext1}
Let $2<p<\infty$.
Then 
$$
\sup _{\bA \in \mathcal{K}}
\; |\det \mathcal{E}_\bA | = 2^{-d}  \, ,
$$
and 
\begin{equation}\label{eq:inf_rotation}
 \inf_{\boldsymbol{\mathcal A}\in \cK }
\; K_{\bA,p}
= \frac{2^{d/2}}{p^{d/p}}.
\end{equation}
The infimum is attained 
 if and only if $\bA=\bRo_U$, $U\in\mathrm{U}(2d,\C)$, such that $U^tU$  has the form 
\begin{equation}\label{eq:max_rotation_UtU}
    U^t U=
\begin{psmallmatrix}
0 & (U^tU)_{12}\\
(U^tU)_{21} & 0
\end{psmallmatrix}.
\end{equation}

In addition, every local extremum of  $K_{\bA,p} $  is already a
global extremum. 
\end{theorem}

We are now ready to optimize the 
determinant of the
block matrix $
\mathcal{E}_\bA =\begin{psmallmatrix}
   A_{12} & B_{12} \\ A_{22} & B_{22}  \end{psmallmatrix}$ among all
 $U=A+iB \in U(2d, \C )$. 
  Let us first rewrite this submatrix of $\Ro _U$. Let
 $E_0:\rd \to \rdd $ be the isometric embedding $E_0x =(0,x)$.  Then
 $$
 \mathcal{E}_\bA =
\begin{psmallmatrix} A_{12} & B_{12} \\ A_{22} & B_{22} 
\end{psmallmatrix} = [AE_0 \,\, BE_0] \, . 
$$
We seek to maximize the determinant
$$
|\det [AE_0 \,\, BE_0]|
$$
over $U(2d,\C )$.

Setting $W=UE_0 = AE_0 + i BE_0 \in \C ^{2d\times d}$, we find that
\begin{equation}
  \label{eq:cd2}
W^*W = E_0^* U^* U E_0 = E_0^* E_0 = I_d \,.   
\end{equation}
This observation hints at an underlying structure. 

Set
$$
\mathrm{St}(d,2d,\mathbb C)
:=
\{Z\in \mathbb C ^{2d\times d} : Z^*Z=I_d\} \, ;
$$
this set of matrices is usually called the (complex) Stiefel
manifold. By our observation~\eqref{eq:cd2}, for $U=A+iB \in U(2d,\C )$, the matrix
$UE_0$ belongs to this manifold. We extend the target expression
$|\det [AE_0 \,\, BE_0]|$ to the Stiefel manifold by defining
$$
F(Z):=\left|\det\bigl[\operatorname{Re} Z\ \ \operatorname{Im} Z\bigr]\right|,
\qquad
Z\in \mathrm{St}(d,2d,\mathbb C) \, .
$$
On the Stiefel manifold the optimization problem has the following answer. 

\begin{proposition}[Maxima on the complex Stiefel manifold]\label{prop:local_maxima_stiefel}
\textcolor{white}{ }
\begin{enumerate}[(i)]
    \item For every $Z\in {\mathrm{St}(d,2d,\mathbb{C})}$
  \begin{equation}
    \label{eq:ce1}
    F(Z) \leq 2^{-d} \, .
  \end{equation}
  \item Equality $    F(Z) =  2^{-d} $ holds \fif\ $Z^t Z = 0$.
  \item  Every local maximum of $F$ is already a global maximum. 
\end{enumerate}
\end{proposition}

\begin{proof}
\textbf{Step 1.} We first note the invariance properties of $F$:  $F$ is invariant under 
left 
multiplication by
$\mathrm{O}(2d,\mathbb R)$
and right multiplication by $\mathrm{U}(d,\mathbb C)$. 
Indeed, if $W\in \mathrm{O}(2d,\mathbb R)$,
then
\begin{equation}
    \begin{split}
        F(WZ)
& =
\left|\det\bigl[W\,(\Rea Z)\ \ \ W\,(\Ima Z)\bigr]\right|
 =
|\det W|\,F(Z)
=
F(Z).
    \end{split}
\end{equation}
If $U=A+iB\in \mathrm{U}(d,\mathbb C)$ and $\mathcal R _U=
\begin{psmallmatrix}
A & B\\
-B & A
\end{psmallmatrix}$, 
then
\[
\bigl[\operatorname{Re}(ZU)\ \ \operatorname{Im}(ZU)\bigr]
=
\bigl[\operatorname{Re} Z\ \ \operatorname{Im} Z\bigr]\mathcal R _U,
\]
hence
\[
F(ZU)=F(Z)\,|\det \mathcal R _U|=F(Z),
\]
since $\Ro_U\in\Spp\subseteq \mathrm{SL}(2d,\R)$, so $\det \mathcal R _U=1$.

 \textbf{Step 2.} In the next step we reduce an arbitrary  $Z\in
\mathrm{St}(d,2d,\mathbb C)$ to a simple normal form. 
   Set
\[
S:=Z^tZ \, ,
\]
then $S$ is symmetric and complex-valued. Moreover, since $Z^*Z=I_d$, the map
$Z:\mathbb C^d\to \mathbb C^{2d}$ is an isometric embedding. Hence
\[
\|S\|_{\mathrm{op}}
=
\|Z^tZ\|_{\mathrm{op}}
\le
\|Z^t\|_{\mathrm{op}}\|Z\|_{\mathrm{op}}
=
1,
\]
and all singular values of $S$ belong to the interval $[0,1]$.

By a version of the singular value decomposition  for complex symmetric
matrices, known as the Takagi factorization theorem~\cite{HJ13},  there exist
\[
V\in \mathrm{U}(d,\mathbb C),
\qquad
\Sigma=\operatorname{diag}(\sigma_1,\dots,\sigma_d),
\qquad
0\leq\sigma_j\leq 1,
\]
such that
\[
S=V\Sigma V^t.
\]
Since $F$ is invariant under right multiplication by
$\mathrm{U}(d,\mathbb C)$ and thus $F(Z \bar V) = F(Z)$,  we may
replace $Z$ by $Z\overline V$ and assume from now on that 
\[
Z^tZ=\Sigma.
\]

Writing 
\[
Z=X+iY,
\qquad
X,Y\in \R ^{2d\times d} \, , 
\]
the identities  $Z^*Z=I_d$ and $Z^tZ=\Sigma$ imply
\[
X^tX+Y^tY=I_d,
\qquad
X^tY-Y^tX=0,
\]
and
\[
X^tX-Y^tY=\Sigma,
\qquad
X^tY+Y^tX=0.
\]
Thus
\[
X^tY=0,
\qquad
X^tX=\tfrac{1}{2}(I_d+\Sigma),
\qquad
Y^tY=\tfrac{1}{2}(I_d-\Sigma).
\]
Therefore
\[
\bigl[\operatorname{Re} Z\ \ \operatorname{Im} Z\bigr]^t
\bigl[\operatorname{Re} Z\ \ \operatorname{Im} Z\bigr]
= \bigl[X \,\, Y\bigr]^t \bigl[X \,\, Y\bigr]  = 
\tfrac12
\begin{psmallmatrix}
I_d+\Sigma & 0\\
0 & I_d-\Sigma
\end{psmallmatrix}.
\]
Hence the $2d$ column vectors of the matrix
\[
\bigl[\operatorname{Re} Z\ \ \operatorname{Im} Z\bigr]
\]
have the same Gram matrix as the column vectors of
\[
\tfrac{1}{\sqrt2}
\begin{psmallmatrix}
(I_d+\Sigma)^{1/2} & 0\\
0 & (I_d-\Sigma)^{1/2}
\end{psmallmatrix}.
\]
Therefore these two systems of vectors differ by an orthogonal transformation of
$\mathbb R^{2d}$ (see e.g. \cite[Lem.~1.4]{ChuaPlaumannSinnVinzant2017}), that is, there exists $W\in \mathrm{O}(2d,\mathbb R)$ such that
\[
\bigl[\operatorname{Re} Z\ \ \operatorname{Im} Z\bigr]
=
W\,
\tfrac{1}{\sqrt2}
\begin{psmallmatrix}
(I_d+\Sigma)^{1/2} & 0\\
0 & (I_d-\Sigma)^{1/2}
\end{psmallmatrix}.
\]
Since $F$ is invariant under left multiplication by $\mathrm{O}(2d,\mathbb R)$, replacing $Z$ by $W
^{-1}Z$ we may assume that
\[
Z=
\tfrac{1}{\sqrt2}\begin{psmallmatrix}(I_d+\Sigma)^{1/2} \\
    \,i(I_d-\Sigma)^{1/2}
\end{psmallmatrix}.
\]
In this  normal form, the determinant function $F$ possesses the simple
form 
\[
F(Z) =
\Big|
\det\Big(
\tfrac{1}{\sqrt2}
\begin{psmallmatrix}
(I_d+\Sigma)^{1/2} & 0\\
0 & (I_d-\Sigma)^{1/2}
\end{psmallmatrix}
\Big)
\Big|
=
2^{-d}\det(I_d-\Sigma^2)^{1/2},
\]
and in closed form, 
\[
F(Z)=2^{-d}\prod_{j=1}^d (1-\sigma_j^2)^{1/2}.
\]

\textbf{Step 3.} We conclude that  $F(Z)\le 2^{-d}$, and  equality
holds if and only if
$\sigma_j=0$ for all $j$, namely, if and only if $Z^tZ=0$. This proves
claims (i) and (ii).

Now, assume that $Z^tZ\neq 0$, so that $\sigma_j>0$ for at least one
$j$, and  set
\[
\Sigma_t:=(1-t)\Sigma,
\qquad
Z_t:=
\tfrac{1}{\sqrt2}
\binom{(I_d+\Sigma_t)^{1/2}}{\,i(I_d-\Sigma_t)^{1/2}}.
\]
Then  for $0<t< 1$ small enough, $Z_t\in \mathrm{St}(d,2d,\mathbb C)$
and $Z_t\to Z$ as $t\to 0$. Furthermore, 
\[
F(Z_t)
=
2^{-d}\prod_{j=1}^d \bigl(1-(1-t)^2\sigma_j^2\bigr)^{1/2}
>
2^{-d}\prod_{j=1}^d (1-\sigma_j^2)^{1/2}
=
F(Z).
\]
Thus $Z$ cannot be a local maximum unless $Z^tZ=0$. This proves claim
(iii). 
\end{proof}

\begin{proof}[Proof of Theorem~\ref{thm:ext1}]
Recall that $E_0x = (0,x)$ is the embedding from $\rd $ into $\rdd
$. Now,  for $U=A+iB\in \mathrm{U}(2d,\mathbb C)$  define the map 
$$
\pi (U) = U E_0 \, .
$$
By the motivating observation \eqref{eq:cd2}, $\pi $ maps 
$\mathrm{U}(2d,\mathbb C)$ to the Stiefel manifold $
\mathrm{St}(d,2d,\mathbb C)$,  and in this notation the target
function is just 
$$
|\det [AE_0 \, \, BE_0]| = F(\pi (U)) \, ,
$$
 where  $F$ was defined before   Proposition \ref{prop:local_maxima_stiefel}. 

Clearly the mapping  $\pi $ is  continuous and  open, and it is also surjective. To see this, let $Z\in
\mathrm{St}(d,2d,\mathbb C)$ and extend its $d$ orthonormal columns to
a $2d\times 2d$-matrix $U$  with $2d$ orthonormal columns via Gram-Schmidt
orthogonalization. Then $\pi (U) = Z$ and $\pi $ is surjective.

 Therefore
$U_0= A+iB \in \mathrm{U}(2d,\mathbb C)$ is a  maximum of $F(\pi(U))=|\det [AE_0
\, \, BE_0]|$ if and only if $\pi(U_0)$ 
is a maximum of $F$. Likewise, $U_0$ is a local maximum \fif\ $\pi
(U_0)$ is a local maximum.

The desired conclusion now follows from Proposition~\ref{prop:local_maxima_stiefel}.
\end{proof}

\section{General \mfr s and optimality of the Wigner distribution}\label{sec:gen_optimization}

    Let $\bA = \bV_Q \bD_L \bRo_U$ be a pre-Iwasawa decomposition of $\bA\in\Sp$.
We have seen that the action of a \mfr\ takes place in the
orthogonal part $\bRo _U$ of the pre-Iwasawa decomposition.
We have observed in \eqref{eq:hmhm2} that the quantity $|\det \mathcal{E}_\bA|=| \det \begin{psmallmatrix}
    \bA_{12} & \bA_{14} \\ \bA_{22} & \bA_{24} 
\end{psmallmatrix}|$ 
in the
constants of the Lieb-type inequalities is  unbounded over $\Sp$.  It
seems therefore  more reasonable to  consider the quantity $|\det \mathcal{E}_{\bRo_U}|$ for the comparison of different \mfr s. 
This amounts  to optimizing   the normalized functional 
\begin{align}\label{eq:const_normalized}
  \inf_{\substack{\bA \in \Sp,\\ \bA = \bV_Q\bD_L \bRo_U}}
\;
  |\det L|^{1/2-1/p} K_{\bA , p}  = \left(\tfrac{2}{p}\right)^{d/p} \inf _{U \in
  U(2d, \C )} |\det \mathcal{E}_{\bRo _U}| ^{\,1/p-1/2}  =
\frac{2^{d/2}}{p^{d/p}} \,
\end{align}
for $2<p<\infty$, where the final value comes from Theorem~\ref{thm:ext1}. The statement follows analogously for $1\leq p<2$.

Since for the \stft\ and the $\tau $-Wigner distributions the
corresponding symplectic matrices and their pre-Iwasawa decompositions
have already been calculated in ~\cite{CorderoRodino2022,GroechenigShafkulovska_UP}, it is an easy task to verify that they are minimizers of the normalized functional \eqref{eq:const_normalized}.

\subsection*{Optimality of the STFT}
The \stft\ $V_gf$ coincides with the \mfr\ $\W_{\bA } (f,g)$ for the
symplectic matrix  
\begin{equation} \label{eq:metastft}
{\bf \mathcal{A}}=
\begin{psmallmatrix}
I_d & -I_d & 0 & 0\\
0 & 0 & I_d & I_d\\
0 & 0 & 0 & -I_d\\
-I_d & 0 & 0 & 0
\end{psmallmatrix}.
\end{equation}
    Its  pre-Iwasawa decomposition of $\bA $ is given by
    \begin{equation}\label{eq:STFT-iwasawa}
        \bA = \bV_{-\frac{1}{2}\begin{psmallmatrix}
            0 & I_d \\ I_d & 0
        \end{psmallmatrix}}
        \cdot \bD_{\sqrt{2}\, I_{2d}}
        \cdot \bRo_{U},
        \quad U = \tfrac{1}{\sqrt{2}}\begin{psmallmatrix}
            I_d & -I_d \\ iI_d & iI_d
        \end{psmallmatrix}  \in\mathrm{U}(2d,\C).
    \end{equation}
Then  $U = \tfrac{1}{\sqrt{2}}
\begin{psmallmatrix}
  I_d & -I_d \\ 0 &0
\end{psmallmatrix}
 + i \frac{1}{\sqrt{2}}
 \begin{psmallmatrix}
   0 &0 \\ I_d & I_d 
 \end{psmallmatrix}$ and thus
 $
 \begin{psmallmatrix}
   A_{12} &  B_{12} \\ A_{22} & B_{22}
 \end{psmallmatrix}
= \frac{1}{\sqrt{2}}  \begin{psmallmatrix}
   -I_d &  0 \\ 0 & I_d  \end{psmallmatrix}
 $. 
Consequently,
$$
|\det  \begin{psmallmatrix}
   A_{12} &  B_{12} \\ A_{22} & B_{22}
 \end{psmallmatrix}
 |  = 2^{-d}\, ,
 $$
 and thus the \stft\ is an optimal \mfr\ with respect to the
 normalized constant.  
  
\subsection*{Optimality of  the Wigner distribution}
The $\tau$-Wigner distribution is given by
    \begin{equation}
    \begin{split}
    \W_\tau (f,g)(x,\omega) &= \int_{\rd} f(x+\tau
                              t)\overline{g(x-(1-\tau)t)}e^{-2\pi i
                              \omega \cdot  t}\, dt \, ,
    \end{split}
    \end{equation}
    and the corresponding \mfr\ is parametrized by the symplectic matrix
    $$
    \bA_{\tau} = \begin{psmallmatrix}
        (1-\tau) I_d & \tau I_d & 0 & 0 \\
        0 & 0 & \tau I_d & -(1-\tau)I_d \\
        0 & 0 & I_d & I_d \\
        -I_d & I_d & 0 & 0
    \end{psmallmatrix}.
    $$
 Its  pre-Iwasawa decomposition  is given by
    \begin{equation}
        \bA _\tau = \bV_{-\frac{(1-2\tau)}{\alpha_\tau^2}\begin{psmallmatrix}
            0 & I_d \\ I_d & 0
        \end{psmallmatrix}} 
        \cdot \bD_{\alpha_\tau I_{2d}} 
        \cdot \bRo_{U_{\tau}},\quad  U_{\tau} = \frac{1}{\alpha_\tau} \begin{psmallmatrix}
            (1-\tau) I_d & \tau I_d \\  i\tau I_d & -i(1-\tau)I_d
        \end{psmallmatrix}  \in\mathrm{U}(2d,\C) 
      \end{equation}
      with $\alpha _\tau = ((1 - \tau)^2 + \tau ^2 )^{1/2}$. 
In this case,
$$
\begin{psmallmatrix}
   A_{12} & B_{12} \\ A_{22} & B_{22}
 \end{psmallmatrix}
= \frac{1}{\alpha _\tau }
\begin{psmallmatrix}
  \tau I_d &  0    \\  0 & ( \tau - 1 ) I_d 
\end{psmallmatrix}.
$$
Consequently,
$$
|\det  \begin{psmallmatrix}
   A_{12} & A_{22} \\ B_{12} & B_{22}
 \end{psmallmatrix}
 |  = ((1 -\tau)^2 + \tau ^2 )^{-d} \tau ^d  (1-\tau )^d \leq 2^{-d}
 $$
with equality precisely for $\tau = 1/2$. Again, the Wigner
distribution turns out to be optimal, in this case for the Lieb-type
\up .

\section{The uncertainty rank of metaplectic Wigner
  distributions} \label{sec:linalg}
In \eqref{eq:c1} we defined the uncertainty rank of a symplectic matrix by means of an alternative decomposition of $\W_\bA$ that includes a parameter $\tau$. In this section we show that the uncertainty rank is well-defined and independent auf $\tau $.
\begin{lemma}[Block determinant identities]\label{lem:ABP-det}
   Let $A = \big( A_{jk}\big)_{j,k = 1,2}$, $B = \big(
  B_{jk}\big)_{j,k = 1,2}$, and $L $ be real $2d\times 2d$ matrices,   and assume that $B$ and $L$ are invertible. Further
  let $P = B^{-1} A=  \big( P_{jk}\big)_{j,k = 1,2}$.  Then 
  \begin{equation} \label{eq:blockdetlemma}
        B\cdot 
        \begin{psmallmatrix}
            P_{12} & 0 \\ 0 & I_d 
        \end{psmallmatrix}
        = \begin{psmallmatrix}
            A_{12} & B_{12} \\ A_{22} & B_{22} 
        \end{psmallmatrix}
        \cdot
        \begin{psmallmatrix}
                I_d & 0 \\ -P_{22} & I_d
            \end{psmallmatrix}, 
            \quad 
            B\cdot 
        \begin{psmallmatrix}
            I & 0 \\ 0 & P_{21} 
        \end{psmallmatrix}
        = \begin{psmallmatrix}
            A_{11} & B_{11} \\ A_{21} & B_{21} 
        \end{psmallmatrix}
        \cdot
        \begin{psmallmatrix}
                0 & I_d  \\ I_d & -P_{11}
            \end{psmallmatrix},
          \end{equation}
          and 
 \begin{equation}\label{eq:c6}
              L \cdot \begin{psmallmatrix}
            A_{12} & B_{12} \\ A_{22} & B_{22} 
        \end{psmallmatrix} = \begin{psmallmatrix}
            (LA)_{12} & (LB)_{12} \\ (LA)_{22} & (LB)_{22} 
        \end{psmallmatrix}\quad \text{and}\quad
        L \cdot \begin{psmallmatrix}
            A_{11} & B_{11} \\ A_{21} & B_{21} 
        \end{psmallmatrix} = \begin{psmallmatrix}
            (LA)_{11} & (LB)_{11} \\ (LA)_{21} & (LB)_{21} 
        \end{psmallmatrix}.
          \end{equation}
          In particular, 
          \begin{equation}\label{eq:c7}
              L\cdot B\cdot \begin{psmallmatrix}
            P_{12} & 0 \\ 0 & I_d 
        \end{psmallmatrix}
        = L \begin{psmallmatrix}
            A_{12} & B_{12} \\ A_{22} & B_{22} 
        \end{psmallmatrix}
        \cdot
        \begin{psmallmatrix}
                I_d & 0 \\ -P_{22} & I_d
            \end{psmallmatrix}
        = \begin{psmallmatrix}
            (LA)_{12} & (LB)_{12} \\ (LA)_{22} & (LB)_{22} 
        \end{psmallmatrix}
        \cdot
        \begin{psmallmatrix}
                I_d & 0 \\ -P_{22} & I_d
            \end{psmallmatrix}.
          \end{equation}
  \end{lemma}

  \begin{proof}
 From 
$A = BP$ we obtain 
\begin{align}
\begin{cases}
    A_{12} = B_{11}\,P_{12} + B_{12}\,P_{22}\,  
    \\
A_{22} = B_{21}\,P_{12} + B_{22}\,P_{22} 
\\
A_{11} = B_{11}P_{11}+ B_{12}P_{21} \\
A_{21} = B_{21}P_{11}+B_{22} P_{21}
\end{cases}  
\quad \Leftrightarrow \qquad 
\begin{cases}
    B_{11}\,P_{12} = A_{12} -B_{12}\,P_{22}    
    \\
B_{21}\,P_{12} = A_{22} - B_{22}\,P_{22}
\\
B_{12}P_{21} = A_{11} - B_{11}P_{11} \\
B_{22}P_{21} = A_{21}-B_{21}P_{11} 
\,.
\end{cases}  
\end{align} 
A direct computation shows
\[
B
\begin{psmallmatrix}
P_{12} & 0\\
0 & I_d
\end{psmallmatrix}
=
\begin{psmallmatrix}
    B_{11}\,P_{12}  & \,\,\,B_{12} \\ B_{21}\,P_{12} & \,\,\, B_{22} 
\end{psmallmatrix}
= 
\begin{psmallmatrix}
            A_{12} & B_{12} \\ A_{22} & B_{22} 
        \end{psmallmatrix} \cdot
\begin{psmallmatrix}
I_d & 0\\
-P_{22}   & I_d
\end{psmallmatrix}
\]
and 
\[
B
\begin{psmallmatrix}
I_d & 0 \\ 0& P_{21}
\end{psmallmatrix}
=
\begin{psmallmatrix}
    B_{11}\,\,\, & B_{12}\,P_{21}   \\
    B_{21} \,\,\, & B_{22}\, P_{21}
\end{psmallmatrix}
= 
\begin{psmallmatrix}
            A_{11} & B_{11} \\ A_{21} & B_{21} 
        \end{psmallmatrix} \cdot
\begin{psmallmatrix}
0 & I_d\\ I_d & -P_{11}
\end{psmallmatrix},
\]
which proves \eqref{eq:blockdetlemma}. The equations \eqref{eq:c6},
and consequently, \eqref{eq:c7}, follow from writing  $L= \big(
L_{jk}\big)_{j,k = 1,2}$ in blocks and directly computing each side of
\eqref{eq:c6}. 
\end{proof}
We apply this to $\tau U = A_\tau +iB_\tau$ and $P_\tau =
B_\tau^{-1}A_\tau$ and will obtain an explicit formula for the
uncertainty rank of $\bA$.
\begin{proposition}\label{lem:tau_indep}
  Let
  $$
  \bA =  \bV_Q \bD_L \bRo_U =     \begin{psmallmatrix}
        I & 0 \\ Q & I
    \end{psmallmatrix} \, \begin{psmallmatrix}
        L & 0 \\ 0& L^{-t} 
    \end{psmallmatrix}  \,  
    \begin{psmallmatrix}
        A & B \\ -B  & A
    \end{psmallmatrix}
 $$ 
 be a pre-Iwasawa decomposition of $\bA = \big( \bA_{jk} \big)_{j,k=1,
   \dots , 4} \in\Sp$.
    Further set $\tau U = A_\tau+iB_\tau$,
    and  $P_\tau = B_\tau^{-1} A_\tau$,  whenever $B_\tau$ is
    invertible. Then 
    the following hold:
\begin{enumerate}[(i)]
    \item A formula for the uncertainty rank of $\bA $:
    \begin{equation}\label{eq:c8}
        k = k(\bA ) =  \mathrm{rk} (P_\tau)_{12} 
        = \mathrm{rk}
        \begin{psmallmatrix}
            A_{12} & B_{12} \\
            A_{22} & B_{22}
        \end{psmallmatrix} - d =\mathrm{rk}
        \begin{psmallmatrix}
            \A_{12} & \A_{14} \\
            \A_{22} & \A_{24}
        \end{psmallmatrix} - d=\mathrm{rk}
        \begin{psmallmatrix}
            \A_{11} & \A_{13} \\
            \A_{21} & \A_{23}
        \end{psmallmatrix} - d \,.
        \end{equation}
        In particular, $k(\bA )$ 
is independent of the particular choice of $\tau$.
\item $k(\bA ) = d$ if and only if  $\begin{psmallmatrix}
            \A_{12} & \A_{14} \\
            \A_{22} & \A_{24}
        \end{psmallmatrix} $ is invertible. 
\item $k(\bA ) = d$ if and only if $\begin{psmallmatrix}
            \A_{11} & \A_{13} \\
            \A_{21} & \A_{23}
        \end{psmallmatrix} $ is invertible. 
\end{enumerate}
\end{proposition}
\begin{proof}
We first prove the statement (i) for $\bRo_U$. 
Let
\[
U = A + iB \in U(2d,\C),
\qquad A,B \in \mathbb{R}^{2d\times 2d},
\]
For $\tau=e^{i\theta}$, $\theta\in\mathbb{R}$,  
\[
\tau U = A_\tau + i B_\tau,
\]
where 
\begin{equation}
  \label{eq:cc3}
A_\tau  = \Rea(\tau U)= \cos\theta\,A - \sin\theta\,B,
\qquad
B_\tau   = \Ima(\tau U)= \sin\theta\,A + \cos\theta\,B.  
\end{equation}
Assume that $B_\tau$ is invertible.
Applying Lemma \ref{lem:ABP-det} with $
A=A_\tau$ and $ B=B_\tau $,
we obtain
\begin{equation}\label{eq:theta_identity}
B_\tau\,\begin{psmallmatrix} (P_\tau)_{12} & 0 \\ 0 & I_d \end{psmallmatrix}
=
\begin{psmallmatrix}
(A_\tau)_{12} & (B_\tau)_{12}\\
(A_\tau)_{22} & (B_\tau)_{22}
\end{psmallmatrix}  \begin{psmallmatrix}
    I_d & 0 \\ -(P_\tau)_{22} & I_d
\end{psmallmatrix}.
\end{equation}
Using \eqref{eq:cc3} blockwise as 
\[
(A_\tau)_{j2} = \cos\theta\,A_{j2} - \sin\theta\,B_{j2},
\qquad
(B_\tau)_{j2} = \sin\theta\,A_{j2} + \cos\theta\,B_{j2},
\]
the matrix on the right-hand side of \eqref{eq:theta_identity} factorizes as
\begin{equation}\label{eq:B_taudiagP_general}
    \begin{psmallmatrix}
A_{12} & B_{12}\\
A_{22} & B_{22}
\end{psmallmatrix} 
 \begin{psmallmatrix}
\cos\theta \, I_d & \sin\theta\, I_d\\
-\sin\theta \, I_d & \cos\theta\,  I_d
 \end{psmallmatrix}
 \, \begin{psmallmatrix}
    I_d & 0 \\ -(P_\tau)_{22} & I_d
\end{psmallmatrix}
=  \begin{psmallmatrix}
A_{12} & B_{12}\\
A_{22} & B_{22}
\end{psmallmatrix} \Ro_{\tau I_d}  \V_{-(P_\tau)_{22}}\, .
\end{equation}
Since all other  factors on both sides of \eqref{eq:theta_identity} are invertible,
\begin{equation}\label{eq:rank_tau_indep}
    k = \mathrm{rk}(P_\tau)_{12} = \mathrm{rk}\, 
    \begin{psmallmatrix}(P_\tau)_{12} & 0 \\ 0 & I_d\end{psmallmatrix}
    - d = \mathrm{rk}\begin{psmallmatrix}
A_{12} & B_{12}\\
A_{22} & B_{22}
\end{psmallmatrix} - d. 
\end{equation}
We note that the right-hand side of \eqref{eq:rank_tau_indep} is constant and  independent of $\tau$
as long as $B_\tau$ is invertible. (By continuity one can assign a
value to the finitely many $\tau$ for which $B_\tau $ is not
invertible, cf. \cite[Lem.~4.3]{GroechenigShafkulovska_UP}.)
In particular, the uncertainty rank of $\bA $ is defined
unambiguously. 
     A direct computation shows
\begin{equation}\label{eq:ba_expand}
    \bA = \bV_Q \bD_L \bRo_U = \begin{psmallmatrix}
        I & 0 \\ Q & I
    \end{psmallmatrix} \begin{psmallmatrix}
        L & 0 \\ 0 &L^{-t}
    \end{psmallmatrix} \,
    \begin{psmallmatrix}
      A & B \\ -B & A
    \end{psmallmatrix}
    = 
    \begin{psmallmatrix}
        LA & LB \\ QLA -L^{-t}B & QLB +L^{-t}A
    \end{psmallmatrix}.
\end{equation}
Since $L$ is invertible, it does not affect the rank; thus by \eqref{eq:c6} and \eqref{eq:ba_expand},
\begin{equation}
    k =  \mathrm{rk}\, \Big(L\cdot 
    \begin{psmallmatrix}
A_{12} & B_{12}\\
A_{22} & B_{22}
\end{psmallmatrix} \Big) - d =  \mathrm{rk}\begin{psmallmatrix}
(LA)_{12} & (LB)_{12}\\
(LA)_{22} & (LB)_{22}
\end{psmallmatrix} - d
 =  \mathrm{rk}\begin{psmallmatrix}
\A_{12} & \A_{14}\\
\A_{22} & \A_{24}
\end{psmallmatrix} - d. 
\end{equation}

Statement (ii) is clear because $k(\bA )=d$ is equivalent to $\mathrm{rk}\begin{psmallmatrix}
\A_{12} & \A_{14}\\
\A_{22} & \A_{24}
\end{psmallmatrix} = 2d$, which amounts to invertibility. 

Statement (iii) follows analogously, using the fact that $P_\tau$ is symmetric, so
$$\mathrm{rk}((P_\tau)_{12}) = \mathrm{rk}((P_\tau)_{12}^t) =  \mathrm{rk}((P_\tau)_{21}).$$
\end{proof}
\section{Extremizers for inequalities with the \stft}\label{sec:app}
In the final section we provide the proofs that the extremizers in
Lieb's inequalities for the \stft\ are matched Gaussians.  The
classification of the extremizers for the \stft\ are stated as facts
by Lieb~\cite{Lieb1990},  and the proofs were undoubtedly known to him. To
the best of our knowledge these are not published, and the more recent
literature on extremizers for entropy inequality~\cite{frank23} does
not cover the 
\stft . In this section we offer our own proofs for these facts, as
they are needed to treat the case of the general \mfr s. 

\subsection{Extremizers of Lieb's inequality}
We first treat the multivariate version of Lieb's inequalities. 
Lieb's inequality~\eqref{eq:lieb_Vgf} interprets the \stft\ (or rather
the ambiguity function) as a \ft\ and applies  the
Hausdorff-Young inequality followed by Young's convolution
inequality. For both inequalities the optimal constants and the
extremizers are known in the multivariate
case~\cite{brascamp-lieb}  and \cite[Thm.~4.5]{Lieb-gauss}. Lieb then concludes that, if $p\not=2$ and $f,g\in L^2(\mathbb R^d)\setminus\{0\}$, for almost all  $x \in \rd $
\begin{equation}
  \label{eq:cd20}
  f(t+\tfrac{x}{2}) \bar{g}(t-\tfrac{x}{2}) = D(x) e^{-H_x t\cdot t +
    b_x \cdot t}
\end{equation}
with $H_x \in \R ^{d\times d}$ symmetric with positive real part,
$b_x \in \C ^d$, and $D(x ) \in \C $. Furthermore,
\begin{align} \label{eq:cd3a}
  |f(t)| &= e^{-Ht\cdot t + b_1\cdot t + c_1} \\
    |g(t)| &= e^{-Ht\cdot t + b_2 \cdot t + c_2} 
\end{align}
with $H,b,b',c,c'$ real-valued, $H\in \R ^{d\times d}$ symmetric positive definite,
$b,b' \in \R ^d, c,c'
\in \R $.
From these identities Lieb derives and
subsequently solves a functional equation 
\cite[Lem.~4]{Lieb1990}. The extension of the functional equation and its
solution in higher dimension is not straightforward and is rather
delicate.  We remark that  the analogous result follows from
\cite[Thm.~3.9.]{Lewicka2016} with $n=3$, and could be used for
 another proof.

In the following we provide an alternative and simpler argument to
find the extremizers of Lieb's inequality \eqref{eq:lieb_Vgf} for $2<p<\infty$. We note that Lieb's
inequality is invariant under metaplectic operators. In particular,
for extremizers $f,g$ of \eqref{eq:lieb_Vgf} it  also follows that
\begin{equation}
  \label{eq:3}
  \intrdd |V_{\widehat{g}}  \widehat{f}(z)|^p\, dz = \Big(\tfrac{2}{p} \Big) ^d
  \Big(\| \widehat{f}\|_2
\|\widehat{g}\|_2 \Big) ^p  \, .
\end{equation}
Consequently, the above conclusions hold for $\widehat{f}$ and $\widehat{g}$,
i.e.,
\begin{align}\label{eq:cd3b}
  |\widehat{f}(\xi)| &= e^{-H'\xi\cdot \xi + b'_1\cdot \xi + c_1'} \\
    |\widehat{g}(\xi )| &= e^{-H'\xi \cdot \xi + b'_2\cdot \xi + c_2'} \, . 
\end{align}
Here is the new observation that avoids delicate issues of
measurability: since  $\widehat{f} $ and $\widehat{g}$ have Gaussian decay,
both  $f$ and $g$ can be extended to an entire function on $\C ^d$ of
order $2$. (More precisely, we can correct them on a set of measure
$0$ so that they become entire functions.) 

We claim neither  $f$ nor  $g$ can have a zero on $\C ^d$.

First by \eqref{eq:cd3a}  both $f$ and $g$ do not have zeros on $\R^d$, therefore the factor  $D(x ) \neq 0$ for almost   all $x \in \R^d
$ in \eqref{eq:cd20}. 

For fixed $x \in \R $, the identity  \eqref{eq:cd20} in the variable
$t$ can be extended to the complex
space $\C ^d$. If $f$ or $g$ has a complex zero, $f(z_0)=0$ for $z_0
\in \C ^d$, say,  then we
would have  for $t=z_0-x /2$ that
$$
0= D(x ) e^{-H_x t\cdot t +
  b_x \cdot t}$$
or $D(x ) = 0$, which is a contradiction.

Consequently, both $f$ and $g$ are entire functions of order $2$
\emph{without zeros} in $\C ^d$,  and therefore 
are  of the form $f(z) = e^{q(z)}$ for some entire function
$q$. However, since $f$ is of order $2$, it satisfies the growth estimate
$|f(z)| \leq C e^{D|z|^2}$, and it  follows that
$$
\mathrm{Re}\, q(z) \leq A + D|z|^2 \qquad \text{ for all } z \in \C ^d \,
$$
for some $A,C, D > 0$. 
 By the multivariate form of 
Carath{\'e}odory’s inequality~\cite[A.12]{Groechenig2001} it follows that also  $
|q(z)| \leq a'  + b'|z|^2$. Thus $q$ is a quadratic polynomial  and
$f$ is a generalized Gaussian 
$$
f(z) = e^{-H z\cdot z + i Q z\cdot z + b_f\cdot z + c_f}
$$
for suitable symmetric real-valued matrices $H,Q$ with $H$ positive
definite, and $b_f\in \C ^d, c_f\in \C $. Likewise, $g$ is a generalized
Gaussian
\begin{equation}
    g(z) = e^{-\widetilde {H} z\cdot z + i \widetilde{Q} z\cdot z +
      b_g\cdot z + c_g}\, .
\end{equation} 
These Gaussians must be matched, first in $H$, i.e., $\widetilde{H}=H$ because of \eqref{eq:cd3a}, and then also in $Q$ because of 
\eqref{eq:cd20}, 
which now reads
\begin{align}
    D(x) e^{-H_x t\cdot t +
    b_x \cdot t} & = e^{-H (t+x/2)\cdot (t+x/2) + i Q (t+x/2)\cdot (t+x/2) + b_f\cdot (t+x/2) + c_f} \\
    & \quad \quad \cdot e^{- {H} (t-x/2)\cdot (t-x/2) -i \widetilde{Q} (t-x/2)\cdot (t-x/2) + \overline{b_g}\cdot (t-x/2) + \overline{c_g}} \\
    & = e^{-(2 H + i(\widetilde{Q}-Q)) t\cdot t + (i(Q +\widetilde{Q})x+ b_f+\overline{b_g})\cdot t + c_f} \\
    & \quad \quad \cdot  e^{- {H} x\cdot x/2 +i x\cdot
      (Q-\widetilde{Q})x/4 +(b_f - \overline{b_g})\cdot x/2
      +\overline{ c_g}} \, . 
\end{align}
Since all matrices in the exponents are real-valued, equating them
yields $H_x = 2H$, $\tilde{Q } = Q$, $b_x = 2iQx+ b_f+\overline{b_g}$, etc.
Consequently, $f$ and $g$ are matched Gaussians. 

\subsection{Extremizers of the Wehrl-type entropy} \label{sec:wehrlproof}

We write
$$
S_d(p) = - \int _{\rd } p(x) \log p(x) \, dx
$$
for the Shannon entropy of a probability density on $\rd $.  Then the
Wehrl entropy   of an \stft\ $V_gf$, $f,g\in\ltrd$,   is defined as
the Shannon entropy of $|V_gf|^2$:  
\begin{equation}\label{eq:def:stft_entropy1}
    S_{stft}(f,g) = S_{2d}(|V_gf|^2)= -\int _{\rdd } |V_g f(x,\omega)|^2 \,
    \log |V_g f(x,\omega)|^2 \,  dxd\omega
\end{equation} 
Lieb \cite[Thm.~3]{Lieb1990} showed that $S_{stft} (f,g)\geq d$ for
normalized $f,g\in\ltrd$. We show that the lower bound is attained if
and only if $f$ and $g$ are matched Gaussians. To do this, we give a
new proof of the entropy inequality. 
\begin{theorem}\label{thm:entropy_gauss}
For all $\|f\|_{L^2}=\|g\|_{L^2}=1$
    \begin{equation}\label{thm:stft-entropy-ineq}
         S_{stft}(f,g) = -\int |V_g f(x,\omega)|^2 \,
    \log |V_g f(x,\omega)|^2  \,
         dxd\omega \geq  d.
         \end{equation}
The constant is sharp, and  equality holds  if and only if
       $f$ and $g$ are matched Gaussians
       \begin{equation}
    f = c_f \rho (z_1) \widehat{\G}\varphi,\quad g= c_g \rho (z_2)  \widehat{\mathcal{G}}\varphi
  \end{equation}
  for some $\mathcal{G}\in\Spp$ and $z_1,z_2 \in\rdd $. 
\end{theorem}

For the proof we will use an inequality that was conjectured by
Hirshman~\cite{Hirschman1957} and proved by Beckner \cite{Beckner1975}
for the Fourier pair $(f, \hat f )$: 
\begin{equation}\label{eq:H_pairs}
    S_d(|f|^2)+S_d(|\widehat{f}|^2)\geq d(1-\log 2),\quad f,\widehat f\in L^1(\rd),\ \norm{f}_{L^2}=1.
\end{equation}
Minimizers of this inequality were determined by 
\"Ozaydin and Przebinda \cite{OzaydinPrzebinda2004} who proved that equality holds if and only if 
\begin{equation}
    f = c\rho(\lambda) \widehat{\D}_L \varphi, \quad \varphi(t) =
    2^{d/4}e^{-\pi t\cdot t},\ |c|=1,\, \lambda\in\rdd,\,
    L\in\mathrm{GL}(d,\R) \, . 
\end{equation}
Many of their  arguments go back to those in \cite{Lieb-gauss}, and
implicitly  also involve the \stft.  

\begin{proof}[Proof of Theorem \ref{thm:entropy_gauss}]
We first provide an alternative proof of 
\eqref{thm:stft-entropy-ineq}. Compared to  
Lieb's original proof in \cite[Thm.~3]{Lieb1990}, it allows us to
characterize the extremizers.  A direct computation confirms that the lower bound is attained by matched Gaussians. 

We extend the definition of the entropy  to $f\in L^1(\rd)$
by replacing $p$ by $|f|$, whenever the integral converges absolutely. We write $p= \tfrac{|f|}{\norm{f}_{L^1}}$,
then 
\begin{equation}\label{eq:Sd-l1}
    S_d(f) = -\int_{\rd} p(x) \norm{f}_{L^1}\cdot \log
    (p(x)\norm{f}_{L^1})\, dx  =
    S_d(p)\norm{f}_{L^1}-\norm{f}_{L^1}\log \norm{f}_{L^1} \, .
\end{equation}
In particular, for $f\in \ltrd$ with $f,\widehat f\in L^1(\rd)$ the entropy inequality
\eqref{eq:H_pairs} becomes 
\begin{equation}\label{eq:H_pairs-scaled}
    S_d(|f|^2)+S_d(|\widehat{f}|^2)  \geq \norm{f}_{L^2}^2 d(1-\log 2) -2 \norm{f}_{L^2}^2\log \norm{f}_{L^2}^2.
\end{equation}
We will apply this entropy inequality to the \stft\ $V_gf$, and in
doing so we will use several identities for the \stft . 

    Let $f,g\in \ltrd$ be normalized functions with $S_{stft}(f,g)<\infty$ (otherwise there is nothing to prove). Consider the functions
    $$
        F=V_gf,\qquad G=V_fg.
    $$
As mentioned in Section~\ref{sec:gen_optimization}, the \stft\ is a \mfr\ and can be
written as $V_gf = \boldsymbol{\widehat{\mathcal{A}}} (f \otimes \bar{g})$ for $\boldsymbol{\widehat{\mathcal{A}}} \in \Sp $ given
explicitly in \eqref{eq:metastft}.
Using  the symplectic covariance  of the \stft\
\cite[Lem.~9.4.3]{Groechenig2001} we have
$$
        |V_GF(z,\zeta)|= |V_{\boldsymbol{\widehat{\mathcal{A}}} (g\otimes \bar{f})}
        (\boldsymbol{\widehat{\mathcal{A}}} (f \otimes
        \bar{g})(z,\zeta) = |V_{g\otimes\overline f}(f\otimes\overline
        g)(\mathcal{A}^{-1}(z,\zeta))|,\qquad (z,\zeta)\in\R^{4d} \, .
    $$
    Since $\det\mathcal{A}=1$, the two spectrograms have the same entropy. Moreover, by tensorization,
    $$
        V_{g\otimes\overline f}(f\otimes\overline g)(x_1,x_2,\omega_1,\omega_2)
        =V_gf(x_1,\omega_1)V_{\overline f}\overline g(x_2,\omega_2).
    $$
    By the additivity of entropy for tensor products of probability densities and the identity $|V_{\overline f}\overline g(x,\omega)|=|V_gf(-x,\omega)|$, we obtain
    \begin{equation}\label{eq:entropy_tensor}
        S_{stft}(F,G)=S_{stft}(f,g)+S_{stft}(\overline g,\overline f)=2S_{stft}(f,g).
    \end{equation}
    Furthermore, $F,G$ are $L^2$-normalized by the isometry property of the \stft,
    $|F|,|G|\leq 1$, and $|G(z)|=|F(-z)|$, hence
    $S_{2d}(|F|^2)=S_{2d}(|G|^2)=S_{stft}(f,g)<\infty$.
    We treat
    $|F|^2$, $|G|^2$ and
    $|V_G F|^2$ as probability densities on
    $\R^{2d}$ and
    $\R^{4d}$, respectively.
    For two bounded probability densities $p_1,\,p_2$ on $\R^{2d}$ with finite entropies the entropy satisfies the inequality \cite[Thm.~6]{Lieb78}
    \begin{equation}\label{eq:power_entopy}
        S_{2d}(p_1*p_2)\geq \tfrac12(S_{2d}(p_1)+S_{2d}(p_2)+2d\log 2),
    \end{equation}
    with equality if and only if $p_1$ and $p_2$ are real-valued Gaussians with the same covariance matrix \cite[Thm.~1.3]{ElFartassGavalakisKontoyiannis2026}.

    In the following, we denote with $\check G=G(-\cdot)$ the reflection of $G$.

    Let $h_z(\tau)=F(\tau)\overline{G(\tau-z)}$, $z,\tau\in\R^{2d}$. By definition of the \stft,
    its Fourier transform is $\widehat{h_z}(\zeta) =V_G F(z,\zeta)$,
    and its squared $L^2$-norm is the marginal density of the spectrogram $|V_GF|^2$:
    \begin{equation}\label{eq:h_x_norm}
         \norm{h_z}_{L^2}^2 = \lVert\widehat{h_z}\rVert_{L^2}^2 = \int_{\R^{2d}} |V_G F(z,\zeta)|^2 \, d\zeta = \big(|F|^2*|\check G|^2\big)(z).
    \end{equation}
    Since $F,G$ are $L^2$-normalized, by the isometry property of the \stft\ the function
    $z\mapsto \norm{h_z}_{L^2}^2$ is a probability density.

We next compute $\widehat{ h_z}(\zeta )$, which is
  the \stft\ of an \stft . The corresponding formula from \cite[Lem. ~2.2(a)]{CG03} 
  says that   
    $$
    \widehat{h_z}(\zeta ) = V_GF(z,\zeta ) = V_{V_fg}(V_gf)(z,\zeta )
    = e^{ 2\pi i z_2 \zeta _2}  V_gf (-\zeta _2, z_2+\zeta _1)
    \overline{V_fg(-z_1-\zeta _1, \zeta _1) }\, .
    $$
For fixed $z$ this is a product of two functions in $L^2$, and
therefore by Cauchy-Schwarz  we obtain  $\widehat{h_z}\in
L^1(\R^{2d})$. 
We now  apply \eqref{eq:H_pairs-scaled} to $h_z$ and obtain
\begin{equation}
        S_{2d}(|h_z|^2)+S_{2d}(|\widehat{h_z}|^2)   \geq \norm{h_z}_{L^2}^2 2d(1-\log 2) -2 \norm{h_z}_{L^2}^2\log \norm{h_z}_{L^2}^2 .
\end{equation}
Since $|h_z|,|\widehat{h_z}|,\norm{h_z}_{L^2}^2\leq 1$, all entropy integrands are nonnegative. By Tonelli's theorem,
\begin{equation*}
    \begin{split}
        \int_{\R^{2d}} S_{2d}(|h_z|^2)\, dz
        &= -\int_{\R^{2d}}\int_{\R^{2d}} |F(\tau)G(\tau-z)|^2 \log (|F(\tau)G(\tau-z)|^2) \, d\tau \,dz\\
        &= S_{2d}(|F|^2) +S_{2d}(|G|^2)<\infty.
    \end{split}
\end{equation*}
Moreover, $\int_{\R^{2d}}S_{2d}(|\widehat{h_z}|^2)\,dz=S_{stft}(F,G)<\infty$. Consequently, the preceding inequality also implies that $S_{2d}(|F|^2*|\check G|^2)<\infty$.
Thus the entropy of $|V_GF|^2$ can be bounded from below by
     \begin{equation}
         \begin{split}
             S_{4d}(|V_GF|^2) &= -\int_{\R^{2d}}\int_{\R^{2d}}
                                |\widehat{h_z}(\zeta)|^2 \left( \log
                                |\widehat{h_z}(\zeta)|^2 \right) \,
                                d\zeta \, dz =  \int_{\R^{2d}}S_{2d}(|\widehat{h_z}|^2)\, dz\\
             & \geq \int_{\R^{2d}} \Big( \norm{h_z}_{L^2}^2 2d(1-\log 2) -2
               \norm{h_z}_{L^2}^2\log \norm{h_z}_{L^2}^2 -
               S_{2d}(|h_z|^2) \Big) \, dz\\
             & = 2d(1-\log 2) +2 S_{2d}(z\mapsto \norm{h_z}_{L^2}^2)  - \int_{\R^{2d}} S_{2d}(|h_z|^2)\, dz\\
             & \overset{\eqref{eq:h_x_norm}}{=} 2d(1-\log 2) +2 S_{2d}(|F|^2*|\check G|^2)  - \int_{\R^{2d}} S_{2d}(|h_z|^2)\, dz.
         \end{split}
     \end{equation}
Since $F,G$ are normalized, we can also apply \eqref{eq:power_entopy} to conclude that
\begin{equation}
    S_{4d}(|V_GF|^2) \geq 2d(1-\log 2) + S_{2d}(|F|^2) +S_{2d}(|\check G|^2) +2d\log 2  - S_{2d}(|F|^2) -S_{2d}(|G|^2) = 2d.
\end{equation}
By \eqref{eq:entropy_tensor}, this proves \eqref{thm:stft-entropy-ineq}.

Now assume that $S_{2d}(|V_gf|^2)=d$. Then $S_{4d}(|V_GF|^2)=2d$.
This can only be true if equality holds in each inequality we used. By
the equality case in \eqref{eq:power_entopy}, $|F|^2=|V_gf|^2$ is a Gaussian density, say
\begin{equation}
  \label{eq:final}
    |V_gf(z)|^2=C e^{-\pi(z-z_0)\cdot A(z-z_0)},
\end{equation}
  with $A\in\R^{2d\times 2d}$ symmetric positive definite and $C=(\det A)^{1/2}$ by normalization. Since, by a direct computation, $S_{2d}(|V_gf|^2)=d-\log C=d$, we have $C=1$. Consequently, for every $p>0$,
$$
    \int_{\rdd}|V_gf(z)|^p\,dz=(2/p)^{d},
$$
and equality holds in Lieb's inequality \eqref{eq:lieb_Vgf} for every
$p\geq 2$. In conclusion, $f$ and $g$ are matched Gaussians, as
claimed. Alternatively  one could argue with Hardy's \up\ for the
\stft\ to derive  from \eqref{eq:final} and $C=1$ the same conclusion. 
\end{proof}

\end{document}